\documentclass[12pt,a4paper]{amsart}
\usepackage{amssymb}
\usepackage{amsmath}
\usepackage{amsfonts}
\usepackage[english]{babel}
\usepackage[T1]{fontenc}
\usepackage[latin1]{inputenc}
\usepackage{amsthm}
\usepackage{xypic}
\usepackage{a4wide}
\xyoption{all}
\usepackage[all]{xy}
\usepackage{dsfont}
\usepackage{verbatim}
\usepackage{graphicx}
\usepackage{tikz,tikz-cd}
\usepackage[numbers]{natbib}
\usepackage[shortlabels]{enumitem}
\usepackage{mathrsfs}
\usepackage{adjustbox}

\theoremstyle{definition}
\newtheorem{theorem}{Theorem}[section]
\newtheorem{lemma}[theorem]{Lemma}
\newtheorem{cor}[theorem]{Corollary}
\newtheorem{proposition}[theorem]{Proposition}
\newtheorem{remark}[theorem]{Remark}
\newtheorem{remarks}[theorem]{Remarks}
\newtheorem{example}[theorem]{Example}

\numberwithin{equation}{section}

\title[Closed subideals of $\mathcal L(X)$ of higher order]{Closed subideals of $\mathcal L(X)$ of higher order
}

\author{Hans-Olav Tylli and Henrik Wirzenius}

\address{Tylli: Department of Mathematics and Statistics, Box 68,
FI-00014 University of Helsinki, Finland}
\email{hans-olav.tylli@helsinki.fi}
\address{Wirzenius: Institute of Mathematics, Czech Academy of Sciences, \v{Z}itn\'a 25, 115 67 Praha 1, Czech Republic}
\email{wirzenius@math.cas.cz; henrik.wirzenius@gmail.com}


\begin{document}
\begin{abstract}Let $X$ be a Banach space, and  $\mathcal L(X)$ the Banach algebra of bounded linear operators on $X$.
We exhibit a wide variety of behaviour for  closed $n$-subideals of~$\mathcal L(X)$ for various spaces~$X$,  
which highlight significant differences compared to the class of closed ideals.  
Here the closed subalgebra $\mathcal I\subset \mathcal L(X)$ is a closed $n$-subideal of $\mathcal L(X)$ if there is a chain 
 $\mathcal I=  \mathcal J_n\subset\cdots\subset  \mathcal J_1\subset  \mathcal J_0 = \mathcal L(X)$ such that 
 $\mathcal J_k$ is a closed ideal of $ \mathcal J_{k-1}$ for each $k=1,\ldots,n$.
We find explicit spaces~$X$ for which~$\mathcal L(X)$ contains a decreasing sequence~$(\mathcal M_n)_{n\in \mathbb N}$ of closed subalgebras, where for all $n\in\mathbb N$ the 
subalgebra $\mathcal M_n$ is an~$(n+1)$-subideal of $\mathcal L(X)$ but not an $n$-subideal. We also construct non-trivial closed $n$-subideals contained in the compact operators 
$\mathcal K(X)$ for certain Banach spaces $X$ which fail the approximation property. For classical Banach spaces $X$ having an unconditional basis we show that the algebra 
$\mathcal L(X)$ contains decreasing sequences $(\mathcal I_n)_{n\in \mathbb N}$ of subalgebras, where for all $n\in\mathbb N$ the subalgebra  $\mathcal I_n$ is an algebraic~$(n+1)$-subideal of $\mathcal L(X)$ but not an algebraic  $n$-subideal.
\medskip

\emph{Accepted to appear in Canadian Journal of Mathematics.}
\end{abstract}

 \maketitle

\section{Introduction}\label{intro1}

The identification or even classification of the closed ideals of the Banach algebra $\mathcal L(X)$ of the bounded operators on various Banach spaces $X$
is a topic of longstanding interest and importance,  see e.g. \cite[Chapter 5]{Pi80} and the early survey \cite{LL05}.
Recently there has been very significant  advances, see e.g. \cite{SZ18}, \cite{JPS20}, \cite{JS21}, \cite{FSZ21} and their references. 
The purpose of this paper is to study closed as well as algebraic $n$-subideals of $\mathcal L(X)$ for $n \ge 2$. These concepts concern a weaker ideal structure 
of $\mathcal L(X)$, which exhibits many surprising properties.

Let  $\mathcal A$ be a Banach algebra  over the real or complex scalars, $\mathcal I\subset \mathcal A$ be a subalgebra and  $n\in\mathbb N$.
We say that $ \mathcal I$ is an \textit{algebraic} $n$-\textit{subideal}  of $\mathcal A$ 
if there is a sequence $\mathcal J_0,\ldots,  \mathcal J_n$ of subalgebras of $\mathcal A$ such that
\begin{equation}\label{3103}
 \mathcal I=  \mathcal J_n\subset\cdots\subset  \mathcal J_1\subset  \mathcal J_0 = \mathcal A,
 \end{equation}
where $ \mathcal J_k$ is an ideal of $ \mathcal J_{k-1}$ for each $k=1,\ldots,n$. 
The (algebraic) $n$-subideal  $\mathcal I$ of $\mathcal A$  is  \textit{closed},  if the subalgebras 
$\mathcal I$ and $\mathcal J_k$, $k=1,\ldots, n-1$, in \eqref{3103} are  closed in $\mathcal A$. 
(Note that by continuity of the product it suffices that $\mathcal I$ is closed in $\mathcal A$.)
The  natural graded concept in \eqref{3103} of an algebraic $n$-subideal of  order $n \ge 2$  was introduced by 
Shulman and Turovskii \cite[2.2.1]{ST14}.
Put
\begin{equation}\label{sin}
\mathcal{SI}_n(\mathcal A) = \{ \mathcal I :  \  \mathcal I \textrm{ is a closed $n$-subideal of } \mathcal A\},
\end{equation}
\begin{equation}\label{asin}
\mathcal{ASI}_n(\mathcal A) = \{\mathcal I : \ \mathcal I \textrm{ is an algebraic $n$-subideal of }  \mathcal A\}. 
\end{equation}
We say here that $\mathcal I \in \mathcal{SI}_n(\mathcal A)$ is \textit{non-trivial} if $\mathcal I \notin \mathcal{SI}_{n-1}(\mathcal A)$,
and use similar terminology in the algebraic case  $\mathcal I \in \mathcal{ASI}_n(\mathcal A)$.  

Our principal interest will be  in $\mathcal A=\mathcal L(X)$ for a real or complex Banach space $X$, but a few auxiliary  
results are phrased for arbitrary Banach algebras $\mathcal A$ to ensure wider applicability.
The first examples of non-trivial algebraic $2$-subideals $\mathcal I \in \mathcal{ASI}_2(\mathcal L(\ell^2))$  were obtained by 
Fong and Radjavi  \cite{FR83}, though 
the term subideal was suggested later by Patnaik and Weiss in their studies   \cite{PW13}, \cite{PW12}, \cite{PW14} of algebraic $2$-subideals of $\mathcal L(\ell^2)$.
Subsequently \cite[Section 3]{TW23} demonstrated that there are 
large families of non-trivial  closed $2$-subideals  $\mathcal I \in \mathcal{SI}_2(\mathcal L(X))$  for many classical Banach spaces $X$, including  $L^p(0,1)$ with $p \neq 2$.
To the best of our knowledge the classes $\mathcal{SI}_n(\mathcal L(X))$ and $\mathcal{ASI}_n(\mathcal L(X))$
have not been systematically studied for $n \ge 2$, and no explicit examples are even available of non-trivial subideals of order $n \ge 3$ in $\mathcal L(X)$.
Our focus will be on exhibiting chains of non-trivial closed subideals that lie inside the strictly singular operators $\mathcal S(X)$.
 
In Section \ref{nsubs} we construct  a wide variety of examples of non-trivial $\mathcal I \in \mathcal{SI}_n(\mathcal L(X))$ for $n \ge 2$, 
where the properties turn out to strongly depend on the underlying space $X$.
For instance, Theorem \ref{nsubidchain} exhibits  for certain direct sums $X = \big(\bigoplus_{j=1}^\infty \ell^{p_j}\big)_{\ell^r}$
an infinite decreasing sequence $(\mathcal M_n)$ of closed subalgebras inside $\mathcal S(X)$ such that 
\begin{equation*}
\mathcal M_n \in \mathcal{SI}_{n+1}(\mathcal L(X)) \setminus \mathcal{SI}_n(\mathcal L(X)), \quad n\in\mathbb N.
\end{equation*}

 Section \ref{SectionnotAP}  focuses on chains of non-trivial  closed subideals which are contained in the compact operators $\mathcal K(X)$ 
 for spaces $X$ that fail the approximation property.
In particular, in Theorem \ref{nsubid} we  obtain
for each $n\in\mathbb N$ a closed subspace $Z_n \subset c_0$, 
and a closed subalgebra $\mathcal M_{n}$ of $\mathcal K(Z_n)$  
such that $\mathcal M_n \in \mathcal{SI}_{n+1}(\mathcal L(Z_n)) \setminus \mathcal{SI}_n(\mathcal L(Z_n))$.

Section \ref{algebraic} demonstrates highly dramatic differences between the classes $\mathcal{SI}_n(\mathcal L(X))$ and 
$\mathcal{ASI}_n(\mathcal L(X))$ for $n \ge 2$. 
In fact,  if $X$ is a Banach space with an unconditional basis and $X \oplus X \approx X$, then Theorem \ref{asi3} constructs 
a family the size of the continuum, which consists of (eventually incomparable) decreasing chains $(\mathcal I_n)_{n \in \mathbb N}$ 
contained in $\mathcal K(X)$,  for which 
 \[
 \mathcal I_n \in \mathcal{ASI}_{n+1}(\mathcal L(X)) \setminus \mathcal{ASI}_n(\mathcal L(X)), \quad n \in \mathbb N.
 \]
By contrast,  $\mathcal L(X)$ fails to have any non-trivial closed $n$-subideals for $n \ge 2$ for classical spaces $X$ that include 
$\ell^p, \ 1 \le p < \infty$, and $c_0$ (see Example \ref{coll}). 

The classes $\mathcal{SI}_n(\mathcal L(X))$ and $\mathcal{ASI}_n(\mathcal L(X))$  for  $n \ge 2$ 
have many properties which are not shared by the ideals of $\mathcal L(X)$.
For instance, by  \cite[Theorem 2.1]{TW23} there is a Banach space $X$ and a large family $\mathfrak F$ of closed $2$-subideals of $\mathcal L(X)$ 
such that $\mathcal I$ and $\mathcal J$ are mutually isomorphic as Banach algebras for all $\mathcal I, \mathcal J \in \mathfrak F$.
This is not possible for pairs of different closed ideals of $\mathcal L(X)$ for any Banach space $X$, see e.g. \cite[Added in Proof]{JS21}.
Our results provide further examples of qualitative differences between ideals and subideals.

We refer to \cite{LT77} and \cite{DJT95} for undefined concepts related to  Banach spaces and operator theory, and similarly to \cite{D00} and \cite{P94} for  Banach algebra theory. 
Throughout the paper $X \approx Y$ denotes linearly isomorphic Banach spaces $X$ and $Y$.

%%%

\section{Closed $n$-subideals of $\mathcal L(X)$}\label{nsubs}

%%% 

In this section we exhibit a variety of examples and phenomena concerning  the classes $\mathcal{SI}_n(\mathcal L(X))$ of closed $n$-subideals defined in  \eqref{sin} for various Banach spaces $X$. 
For each $n \ge 2$ we uncover spaces $X$ for which  there are 
closed $(n+1)$-subideals of $\mathcal L(X)$ that fail to be  $n$-subideals (Theorems \ref{general}, \ref{nsubids2} and \ref{nsubids3}).  
The main result  (Theorem \ref{nsubidchain}) constructs  
an infinite decreasing chain $(\mathcal M_n)$ inside $\mathcal S(X)$ of non-trivial  closed $(n+1)$-subideals of $\mathcal L(X)$ for certain direct sums $X$ of classical sequence spaces. 

\smallskip

Clearly the closed 1-subideals $\mathcal I\subset \mathcal L(X)$ are the closed ideals of $\mathcal L(X)$, 
and the  closed $2$-subideals correspond to the closed subideals discussed in \cite{TW23}, \cite{TW25}.
Note that condition \eqref{3103} allows  $\mathcal J_k = \mathcal J_{k-1}$  for some indices $k$, so that  
$\mathcal{SI}_n(\mathcal L(X))  \subset \mathcal{SI}_m(\mathcal L(X))$ for $m > n$. However, 
if $\mathcal I$ is a closed $m$-subideal of $\mathcal L(X)$ for some $m \in \mathbb N$, then 
there is a minimal $n \in \mathbb N$ such that $\mathcal I \in \mathcal{SI}_n(\mathcal L(X))$. 

It is a natural  problem for the class of Banach algebras $\mathcal L(X)$ whether 
\begin{equation}\label{strict}
\mathcal{SI}_n(\mathcal L(X))  \varsubsetneq  \mathcal{SI}_{n+1}(\mathcal L(X))
\end{equation}
holds for any given $n \ge 2$, that is, does $\mathcal L(X)$ contain closed $(n+1)$-subideals $\mathcal I$ that fail to be $n$-subideals.
 Various examples for  $n = 1$ can be found in \cite{TW23} and \cite{TW25}, 
 but the cases $n \ge 2$ require additional ingredients. Note  that if $\mathcal{SI}_n(\mathcal L(X)) = \mathcal{SI}_{n+1}(\mathcal L(X))$, then $\mathcal{SI}_m(\mathcal L(X)) = \mathcal{SI}_n(\mathcal L(X))$ 
for all $m > n$.
Hence, if \eqref{strict} holds for some $n \ge 2$, then also 
 \[
 \mathcal{SI}_{k}(\mathcal L(X))\varsubsetneq \mathcal{SI}_{k+1}(\mathcal L(X)), \quad k = 1,\ldots, n-1.
 \] 

 \begin{remarks}\label{first}
\noindent  (1) The concept of an algebraic $n$-subideal for $n \ge 3$ of a Banach algebra appeared in \cite[2.2.1]{ST14} (and implicitly 
in  \cite[Theorem 2.24]{ST05}).
In the theory of Lie algebras there is a parallel concept of Lie $n$-subideals, which goes back to \cite{Sch51} (as subinvariant subalgebras). 
We refer e.g. to \cite{AS74} for applications of this concept, as well as to 
\cite{KST12} for recent use in Banach Lie algebras.
Note that for Banach algebras $\mathcal A$ the Lie $n$-subideals concerns the Lie product $[x,y] = xy-yx$ on $\mathcal A$. 

Such Lie algebraic concepts for $\mathcal L(X)$ differ significantly from the subideals studied in this paper.
Let $H$ be a complex separable infinite-dimensional Hilbert space.
It is known that $span(I_H)$, $\mathcal K(H)$ and $span(I_H) + \mathcal K(H)$ 
are precisely  the proper non-zero closed Lie ideals of $\mathcal L(H)$, see \cite[Corollary 3]{FMS82}. 
Furthermore,  there are non-trivial algebraic subideals $\mathcal J \in \mathcal{ASI}_2(\mathcal L(H))$ which are Lie ideals of $\mathcal L(H)$, see \cite[Theorem]{V90}.

\smallskip

\noindent (2)  Example \ref{nonil2}, and the discussion preceding it, display spaces $X$  and  closed subalgebras  
$\mathcal I\subset\mathcal L(X)$ such that $\mathcal I \notin \mathcal{SI}_n(\mathcal L(X))$ for any $n \in \mathbb N$.
\end{remarks}
 
We commence our discussion by recording a couple of useful general observations about  $n$-subideals. Firstly, any 
 non-zero closed $n$-subideal   $\mathcal I$ of  $\mathcal L(X)$
contains the closed ideal  $\mathcal A(X)  = \overline{\mathcal F(X)} \subset \mathcal L(X)$, which consists of the approximable operators $X \to X$. Here  $\mathcal F(X)$  is the class of bounded finite-rank operators $X \to X$. 
Recall that the Banach space $X$ has the approximation property (A.P.) if for any compact set $D \subset X$ and any $\varepsilon >0$ 
there is  $U \in \mathcal F(X)$ such that 
\[
\sup_{x \in D} \Vert x - Ux\Vert < \varepsilon.
\]
If $X$ has the A.P., then $\mathcal K(Y,X)=\mathcal A(Y,X)$ for any space $Y$, see e.g. \cite[Theorem 1.e.4]{LT77}.

The following fact is a variant of \cite[Theorem 2.5.8.(i)]{D00}.

\begin{proposition}\label{propA}
Let $X$ be a  Banach space and $n\in\mathbb N$. 

\smallskip

(i) If $\mathcal I \in \mathcal{ASI}_n(\mathcal L(X))$  is non-zero,  
then $\mathcal F(X)\subset \mathcal I$.

(ii) If  $\mathcal I \in \mathcal{SI}_n(\mathcal L(X))$  is non-zero, then $\mathcal A(X) \subset \mathcal  I$.
In  particular, if $X$ has the A.P., then  $\mathcal K(X) \subset \mathcal  I$.
\end{proposition}
\begin{proof}
(i) For the proof we introduce $\mathcal{ASI}_0(\mathcal L(X))=\{\mathcal L(X)\}$. Note that each $\mathcal I\in \mathcal{ASI}_{n+1}(\mathcal L(X))$ is an ideal of some $\mathcal J\in \mathcal{ASI}_{n}(\mathcal L(X))$ for all $n\in\mathbb N\cup\{0\}$. The claim  is verified by induction for $n\ge 0$. The case $n=0$ is obvious, that is, $\mathcal F(X)\subset\mathcal L(X)$.

Next, let $n\in\mathbb N\cup\{0\}$ and assume that $\mathcal  F(X)\subset \mathcal J$ holds for every non-zero $\mathcal  J\in \mathcal{ASI}_n(\mathcal L(X))$. 
Let $\mathcal I$ be a non-zero $(n+1)$-subideal of $\mathcal L(X)$.
It suffices to check that $x^*\otimes x\in \mathcal  I$ for any $x^*\in X^*$
and $x\in X$. 

Towards this, let $T\in \mathcal I$ be a non-zero operator, and pick $y^*\in X^*, y\in X$ such that $y^*(Ty)=1$. Let $\mathcal J\in \mathcal{ASI}_{n}(\mathcal L(X))$ be such that $\mathcal I$ is an ideal of $\mathcal  J$. 
By assumption $\mathcal  J$ contains all rank-one operators, so that 
\begin{equation*}
x^*\otimes x=y^*(Ty)(x^*\otimes x)=(y^*\otimes x)T(x^*\otimes y)\in \mathcal  I.
\end{equation*}
(ii) By part (i) we have $\mathcal F(X)\subset\mathcal I$ and thus  $\mathcal A(X)=\overline{\mathcal F(X)}\subset\mathcal I$. 
If $X$ has the A.P., then $\mathcal K(X)=\mathcal A(X)$ as noted above.
\end{proof}

We next observe that if $\mathcal I\in\mathcal{SI}_{n+1}(\mathcal L(X))\setminus \mathcal{SI}_n(\mathcal L(X))$ for some $n\in\mathbb N$, 
then    $\mathcal I$ fails to have an approximate identity. 
Recall that the net $(e_{\alpha}) \subset \mathcal I$ is an \textit{approximate identity} for the Banach algebra $\mathcal I$ if for all $x \in \mathcal I$ one has
\[
 \lim_{\alpha} e_{\alpha}x = x =  \lim_{\alpha} xe_{\alpha}. 
\]
The case $n = 1$ of the following observation follows from \cite[Lemma 3.1]{TW23}. 

\begin{proposition}\label{ai}
Let $\mathcal A$ be a Banach algebra, and suppose $\mathcal I \in \mathcal{SI}_n(\mathcal A)$ is a closed $n$-subideal for  $n \ge2$. Let 
\begin{equation}\label{nsub}
\mathcal I = \mathcal J_n \subset \mathcal J_{n-1}\subset \cdots \subset \mathcal J_1 \subset \mathcal J_0=\mathcal A
\end{equation}
 be an associated $n$-chain of closed relative ideals for $\mathcal I$. 
 If $\mathcal J_k$ or $\mathcal J_{k-1}$ has an approximate identity for some
 $k \in \{2,\ldots,n\}$, then $\mathcal I$ is a closed $(n-k+1)$-subideal of $\mathcal A$. 
 
 In particular, if $\mathcal I$ or $\mathcal J_{n-1}$ has an approximate identity, then
 $\mathcal I$ is a closed ideal of $\mathcal A$.
 \end{proposition} 
 
 \begin{proof}
 Let $k \in  \{2,\ldots,n\}$ be fixed. If  $\mathcal J_k$ has an approximate identity, then \cite[Lemma 3.1]{TW23} implies that 
 $\mathcal J_k \subset \mathcal J_{k-2}$ is a closed ideal, so that the closed subalgebra $\mathcal J_{k-1}$ is redundant in  \eqref{nsub}.
 By iterating this procedure we get that $\mathcal J_k$ is a closed ideal of $\mathcal A$. 
 
The same argument shows that if $\mathcal J_{k-1}$ has an approximate identity, then $\mathcal J_{k-1}$ is closed ideal of $\mathcal A$.  
Another application of  \cite[Lemma 3.1]{TW23} yields that $\mathcal J_k$ is a closed ideal of $\mathcal A$. 

Thus in both cases  $\mathcal I =  \mathcal J_n$ is a closed $(n-k+1)$-subideal of $\mathcal A$.
If $\mathcal I$ or $\mathcal J_{n-1}$ has an approximate identity, then $\mathcal I$ is a closed ideal of $\mathcal A$ by choosing $k=n$ above.
  \end{proof}
  
 At one extreme the Banach algebra $\mathcal L(X)$ may fail to have any non-trivial  closed $n$-subideals for $n \ge 2$.

\begin{example}\label{coll}
(1)  Let $X$ be an infinite-dimensional  Hilbert space, or any of  the spaces from 
\begin{equation}\label{spaces}
\{\ell^p:  1 \le p < \infty\} \cup \{c_0\}.
\end{equation}
Then $\mathcal {SI}_n(\mathcal L(X)) = \mathcal {SI}_1(\mathcal L(X))$ for $n \ge 2$.

For the spaces $X$ from \eqref{spaces}, this follows from Proposition \ref{propA} and the fact that the compact operators $\mathcal K(X)$ form the only proper non-zero closed ideal of $\mathcal L(X)$,
see e.g. \cite[5.1-5.2]{Pi80}. For arbitrary infinite-dimensional Hilbert spaces $X$ one applies part (2) below. On the other hand, the classes  $\mathcal{ASI}_n(\mathcal L(X))$ behave very differently, see Theorem \ref{asi3}.

\smallskip

\noindent (2) Let  $\mathcal A$ be a $C^*$-algebra, and suppose that $\mathcal I \subset \mathcal A$ is a closed $n$-subideal for some $n \ge 2$. 
Then Proposition \ref{ai} implies 
that $\mathcal I$ is already a closed ideal of $\mathcal A$. Namely, any closed ideal $\mathcal J$ of a $C^*$-algebra is itself a $C^*$-algebra and
has an approximate identity, see e.g. \cite[Theorem 3.2.21]{D00}.
\end{example}
 
 \medskip
 
Let $\mathcal  A$ be a Banach algebra, and  $\mathcal  J \subset \mathcal  A$ be a closed ideal. For $k \ge 2$ put 
\[
\mathcal J^k: = span\{a_1  \cdots a_k \mid  a_1,\ldots, a_k\in \mathcal J\}.
\]
The power  ideals $\mathcal J^k$ need not be closed in $\mathcal A$ for $k \ge 2$, and there are relevant examples among the Banach algebras 
$\mathcal A \subset \mathcal L(X)$ for specific spaces $X$.
Let $(\mathcal N(X), \Vert \cdot \Vert_{\mathcal N})$  be the Banach operator  ideal of the nuclear operators on $X$.
Dales and Jarchow \cite[Lemma 3.4]{DJ94} observed that
$\mathcal N(X)^2$ has infinite codimension in $\mathcal N(X)$ for any infinite-dimensional Banach space $X$, whereas 
$\mathcal N(X)^2$ is $\Vert \cdot \Vert_{\mathcal N}$-dense in $\mathcal N(X)$.
Similar properties hold for $\mathcal A(P)^2 \subset \mathcal A(P)$ with respect to the operator norm by \cite[Theorem 4.2]{DJ94}, where $P$ is a Pisier space. 
For general Banach algebras $\mathcal A$ there are many further examples, see e.g. \cite[p. 198]{D77}.

\smallskip

The following observation is a starting point for constructing higher subideals. The crucial remaining step (see e.g. Theorem \ref{general} below) consists of finding
useful conditions that ensure the non-triviality of the subideals, as strict inclusions in the chain \eqref{3103} of relative ideals for $\mathcal I$  
do not yet imply that  $\mathcal I$ is a non-trivial $n$-subideal.

\begin{lemma}\label{nsubpropv1}
Let $\mathcal A$ be a Banach algebra and $n\in\mathbb N\cup\{0\}$ be fixed.
\begin{itemize}
\item[(i)] Suppose that $\mathcal J \varsubsetneq \mathcal A$ is 
an ideal  and  $\mathcal M\subset \mathcal J$ is a subalgebra.
 Put  $\mathcal L_{k}=\mathcal M+\mathcal J^{k+1}$ for $k = 0, \ldots, n$. Then 
\[
\mathcal L_n\subset \cdots\subset \mathcal L_1\subset \mathcal L_0=\mathcal J \varsubsetneq \mathcal A
\]
is a chain of relative ideals, that is, $\mathcal L_{k}$ is an ideal of $\mathcal L_{k-1}$ for $k = 1,\ldots, n$.
In particular, $\mathcal L_n \in \mathcal{ASI}_{n+1}(\mathcal A)$.

\smallskip

\item[(ii)] Suppose that $\mathcal J \varsubsetneq \mathcal A$ is  a closed  ideal and $\mathcal M\subset \mathcal J$ is a subalgebra.
 Let $\mathcal M_k=\overline{\mathcal L_k}$ for $k = 0,\ldots, n$, where $\mathcal L_{k}$ is defined in (i). Then 
\[ 
\mathcal M_n\subset \cdots\subset \mathcal M_1\subset \mathcal M_0=\mathcal J \varsubsetneq \mathcal A
\] 
is a chain of closed relative ideals, so that $\mathcal M_n \in \mathcal{SI}_{n+1}(\mathcal A)$.

\smallskip

\item[(iii)] If in addition $\mathcal J^{n+1}\subset \mathcal M$, then  $\mathcal M \in \mathcal{ASI}_{n+1}(\mathcal A)$
and $\overline{\mathcal M} \in \mathcal{SI}_{n+1}(\mathcal A)$.
\end{itemize}
\end{lemma}

\begin{proof}
(i) The inclusion $\mathcal M\subset \mathcal J$ implies that $\mathcal L_0=\mathcal J$. Clearly $\mathcal L_{k}$ is a linear subspace of $\mathcal L_{k-1}$ for 
$k = 1,\ldots, n$, since $\mathcal J^{k+1} \subset \mathcal J^{k}$. Let $m_1,m_2\in \mathcal M$, $a\in \mathcal J^k$ and $b\in \mathcal J^{k+1}$ be arbitrary. Then 
\[
(m_1+a)(m_2+b)=m_1m_2+(m_1+a)b+am_2\in \mathcal M+\mathcal J^{k+1}=\mathcal L_k.
\] 
In fact, $m_1m_2\in \mathcal M$ since $\mathcal M$ is a subalgebra, $(m_1+a)b\in \mathcal J^{k+1}$ since $\mathcal J^{k+1}$ is an ideal, and $am_2\in \mathcal J^{k+1}$ 
since $a\in \mathcal J^k$ and $m_2\in \mathcal M\subset\mathcal J$. A similar argument shows that $(m_2+b)(m_1+a)\in \mathcal L_k$.  
We conclude that $\mathcal L_{k}$ is an ideal of $\mathcal L_{k-1}$ for $k = 1,\ldots, n$, and 
thus $\mathcal L_n \in \mathcal{ASI}_{n+1}(\mathcal A)$ by definition. 

\smallskip

(ii) Part (i) and the continuity of the product on $\mathcal A$  yield that $\mathcal M_k$ is a closed ideal of $\mathcal M_{k-1}$ for each $k = 1,\ldots, n$, 
and consequently  $\mathcal M_n \in \mathcal{SI}_{n+1}(\mathcal A)$.

\smallskip

(iii)  The additional assumption that $\mathcal J^{n+1}\subset \mathcal M$ implies in parts (i) and (ii) 
that $\mathcal M=\mathcal M+\mathcal J^{n+1} = \mathcal L_n$, as well as $\overline{\mathcal M} = \overline{\mathcal L_n} = \mathcal M_n$.
\end{proof}

The following version  of Lemma  \ref{nsubpropv1} will be applied several times in $\mathcal L(X)$.

\begin{cor}\label{corollaryv2}
Let $X$ be a Banach space. 
\begin{enumerate}
\item[(i)] 
Let $\mathcal J\varsubsetneq \mathcal L(X)$ be an ideal, $T\in \mathcal J$ and  $n\in\mathbb N$. Define $\mathcal L_k=span(T,\ldots,T^k)+\mathcal J^{k+1}$
for $k = 1,\ldots, n$. Then 
\[
\mathcal L_{n}\subset\cdots\subset \mathcal L_1\subset \mathcal J\subset \mathcal L(X)
\]
is a chain of relative ideals, so that $\mathcal L_n\in \mathcal{ASI}_{n+1}(\mathcal L(X))$.

\smallskip

\item[(ii)] Suppose that $\mathcal J\varsubsetneq \mathcal L(X)$ is a closed ideal, $T\in \mathcal J$ and  $n\in\mathbb N$. We define 
$\mathcal M_k=span(T,\ldots,T^k)+\overline{\mathcal J^{k+1}}$ for  $k = 1,\ldots, n$. Then 
\[
\mathcal M_{n}\subset\cdots\subset \mathcal M_1\subset \mathcal J\subset \mathcal L(X)
\]
is a chain of closed relative ideals, so that $\mathcal M_n\in \mathcal{SI}_{n+1}(\mathcal L(X))$.
\end{enumerate}
\end{cor}

\begin{proof}
(i) Let $\mathcal L_0:=\mathcal J$ and consider the subalgebra $\mathcal M:=span(T,T^2,T^3,\ldots)$  of $\mathcal J$. Thus 
$\mathcal L_k=\mathcal M+\mathcal J^{k+1}$ 
for  $k = 0,\ldots, n$, since $T^{r}\in \mathcal J^{k+1}$ for all $r\ge k+1$. The claim now follows from part (i) of Lemma \ref{nsubpropv1}.

\smallskip

(ii) Each $\mathcal M_k$ is closed subspace of $\mathcal L(X)$ as a finite-dimensional extension of $\overline{\mathcal J^{k+1}}$. Hence 
$\mathcal M_k=\overline{\mathcal L_k}$ for  $k = 1,\ldots, n$, where $(\mathcal L_k)$ is the chain of relative ideals from  part (i). 
In fact, 
\[
\mathcal M_k =  span(T,\ldots,T^k) + \overline{\mathcal J^{k+1}}  \subset  \overline{span(T,\ldots,T^k)+\mathcal J^{k+1}} = \overline{\mathcal L_k}  \subset \mathcal M_k\ ,
\]
for each $k$ as $\mathcal M_k$ is closed in $\mathcal L(X)$.  The claim follows from part (ii) of Lemma  \ref{nsubpropv1}.
\end{proof}

\smallskip

We recall that the operator $T\in\mathcal L(X)$ on a finite direct sum $X=X_1\oplus\cdots\oplus X_n$ can be represented as an $n\times n$-operator matrix $T=[T_{jk}]$ with $T_{jk} = P_{j}TJ_{k} \in \mathcal L(X_k,X_j)$. Here $P_{j}: X \to X_j$,  respectively $J_{k}: X_k\to X$, are the natural projections and inclusions related to
the components of  the direct sum $X$. 
 If $T,U\in\mathcal L(X)$, then the following facts are easy to check by using the identity $I_X=\sum_{r=1}^n J_{r}P_{r}$: \begin{equation}\label{reprofoperator}
T=\sum_{j,k=1}^n J_{j}T_{jk}P_{k},
\end{equation}
\begin{equation}\label{productofoperators}[TU]_{jk}=\sum_{r=1}^n T_{jr}U_{rk}\,, \quad 1\le j,k\le n.
\end{equation} 
Let $X$ be a Banach space and $\mathcal I$ be a subset of  $\mathcal L(X)$. 
 We will use the notation
\[
 \begin{bmatrix}
\mathcal I&\mathcal I\\\mathcal I&\mathcal I
\end{bmatrix} =
\left\{ S= \begin{bmatrix}
S_{11}&\mathcal S_{12}\\S_{21}& S_{22}
\end{bmatrix} : S_{ij} \in \mathcal I \textrm{ for } i, j = 1,2 \right\},
\]
to define classes of operators  $S = \begin{bmatrix}
S_{11}&\mathcal S_{12}\\S_{21}& S_{22}
\end{bmatrix}$ on the direct sum $X \oplus X$. 

 The following result contains  a general principle underlying many of  our examples of 
 closed $(n+1)$-subideals that fail to be  $n$-subideals.

\begin{theorem}\label{general}
Let $n\in\mathbb N$. Suppose that $X$ is a Banach space for which there is a closed ideal  $\mathcal I\subset \mathcal L(X)$ and an operator $S\in \mathcal I$ 
such that 
\begin{equation}\label{crit}
S^n\notin \overline{\mathcal I^{n+1}}.
\end{equation} 
Then  $Z=X\oplus X$ admits a non-trivial closed $(n+1)$-subideal 
\[
\mathcal M \in \mathcal{SI}_{n+1}(\mathcal L(Z)) \setminus \mathcal{SI}_{n}(\mathcal L(Z)).
\]
\end{theorem}

\begin{proof}
Let
\[
\mathcal J=\begin{bmatrix}
\mathcal I&\mathcal I\\\mathcal I&\mathcal I
\end{bmatrix} \subset \mathcal L(Z).
\]
It is not difficult to check that $\mathcal J$ is  a closed ideal of $\mathcal L(Z)$.  
Put
\[T=\begin{bmatrix}
S&0\\0&0
\end{bmatrix}\in \mathcal J,
\]
and define
\begin{equation}\label{nsubgen}
\mathcal M_k  :=span(T,\ldots,T^k)+\overline{\mathcal J^{k+1}} \subset \mathcal J
\end{equation}
for $1 \le k \le n$. Then
\[\mathcal M_n \subset \mathcal M_{n-1} \subset \cdots \subset  \mathcal M_1 \subset \mathcal J \subset \mathcal L(Z)
\]
is a chain of closed relative ideals by Corollary \ref{corollaryv2}.(ii), and $\mathcal M_n \in \mathcal{SI}_{n+1}(\mathcal L(Z))$.

\smallskip

We next claim that $\mathcal M_n\notin \mathcal{SI}_n(\mathcal L(Z))$. In view of  Lemma \ref{newlemma} below it suffices to verify that
\begin{equation}\label{1409} 
\begin{bmatrix}
0&0\\
S^n&0
\end{bmatrix} =
\begin{bmatrix}
0&0\\
I_X&0
\end{bmatrix}\circ T^n\notin  \mathcal M_n.
\end{equation}
Suppose to the contrary that $\begin{bmatrix}
0&0\\
S^n&0
\end{bmatrix}\in\mathcal M_n$. Hence  there are scalars $a_1,\ldots, a_n$ 
and  $U = \begin{bmatrix}
U_{11}&U_{12}\\
U_{21}&U_{22}
\end{bmatrix} \in  \overline{\mathcal J^{n+1}}$ with 
\[
\begin{bmatrix}
0&0\\
S^n&0
\end{bmatrix} = \sum_{k=1}^n a_kT^k + U = \begin{bmatrix}
\sum_{k=1}^n a_kS^k+U_{11}&U_{12}\\
U_{21}&U_{22}
\end{bmatrix}.
\]
On the other hand, one verifies  by induction that $\mathcal J^{m}=\begin{bmatrix}
\mathcal I^{m}&\mathcal I^{m}\\
\mathcal I^{m}&\mathcal I^{m}
\end{bmatrix}$ for all $m\in\mathbb N$, so that \[
\overline{\mathcal J^{n+1}}=\begin{bmatrix}
\overline{\mathcal I^{n+1}}&\overline{\mathcal I^{n+1}}\\\overline{\mathcal I^{n+1}}&\overline{\mathcal I^{n+1}}
\end{bmatrix}.
\]
By combining these facts we get  that the component $S^n = U_{21} \in \overline{\mathcal I^{n+1}}$, 
which  contradicts the assumption \eqref{crit} of the theorem.
\end{proof}

 Above we made use of the following basic lemma, which we will use repeatedly.

 \begin{lemma}\label{newlemma}
 Let $n\in\mathbb N$ and suppose that $\mathcal M_n$ is a subalgebra (resp., closed subalgebra) of the Banach algebra $\mathcal A$. 
 If $\mathcal M_n\in\mathcal{ASI}_{n}(\mathcal A)$ (resp., $\mathcal M_n\in\mathcal{SI}_{n}(\mathcal A)$), then $s\cdot t^n\in \mathcal M_n$ for all $s\in\mathcal A$ and $t\in\mathcal M_n$.
 \end{lemma}
 \begin{proof}
 Let
 \[\mathcal M_n=\mathcal J_n\subset \cdots\subset \mathcal J_1\subset\mathcal A\]
 be a chain of relative ideals associated to $\mathcal M_n$ as in \eqref{3103}. 
 Since $s\cdot t\in\mathcal J_1$ and $t\in\mathcal J_k$ for all $k=1,\ldots,n$, by using the relative ideal property at each step of the chain, we obtain that
 $s\cdot t^n\in \mathcal M_n$.
 \end{proof}

Conceptually the most elementary examples of non-trivial closed $(n+1)$-subideals of $\mathcal L(X)$  that fail to be $n$-subideals can be defined  on  
finite direct sums of different $\ell^{p}$-spaces.  For $n \in \mathbb N$,  let  $1 \le  p_1<p_2<\cdots<p_{n+1} \le  \infty$ and define 
\begin{equation}\label{elem}
X_n = \bigoplus_{j=1}^{n+1} \ell^{p_j}. 
\end{equation}
For unicity of notation we use the convention that $\ell^{\infty} = c_0$ if $p_{n+1} = \infty$. 
We equip $X_n$ with the max-norm, though our results are also valid for equivalent norms (see Lemma \ref{BAiso1} below).

\smallskip

Let $X$ and $Y$ be Banach spaces. Recall that $T \in \mathcal L(X,Y)$ is a \textit{strictly singular} operator, 
denoted $T \in \mathcal S(X,Y)$, if the restriction of $T$ does not define a
linear isomorphism $M \to TM$ for any closed infinite-dimensional subspace $M \subset X$. The class $\mathcal S$ is a closed Banach operator ideal in the sense of 
Pietsch \cite{Pi80}, so that $\mathcal S(X)$ is a closed ideal of $\mathcal L(X)$  for any space $X$, see e.g. \cite[Proposition 2.c.5]{LT77} or \cite[Section 1.9]{Pi80}.
Moreover, $\mathcal K(X,Y) \subset \mathcal S(X,Y)$ for any $X$ and $Y$.
The closed ideal $\mathcal S(X_n)$ will be the closed reference ideal $\mathcal I$ of $\mathcal L(X_n)$ in this application of 
Theorem  \ref{general}. We  will repeatedly  use  the following facts.

For any pair of different spaces $Y$ and $Z$  from $\{\ell^p: 1 \le p < \infty\} \cup \{c_0\}$ 
we have
\begin{equation}\label{prop1}
\mathcal L(Y,Z) = \mathcal S(Y,Z) 
\end{equation}
by the total incomparability
of these spaces, see e.g.   \cite[p. 75]{LT77}. If  $X = \ell^q$ with $q > p$ or $X = c_0$, then  by Pitt's theorem
\begin{equation}\label{prop2}
\mathcal L(X, \ell^p) = \mathcal K(X, \ell^p),
\end{equation}
see e.g. \cite[Proposition 2.c.3]{LT77}. Moreover, 
\begin{equation}\label{prop3}
\mathcal S(Y) = \mathcal K(Y)
\end{equation}
for any $Y$ from $\{\ell^p: 1 \le p < \infty\} \cup \{c_0\}$, see e.g.  \cite[p. 76]{LT77} or \cite[Sections 5.1-5.2]{Pi80}.

Properties \eqref{prop1} - \eqref{prop3} imply that $S =  [S_{jk}] \in \mathcal S(X_n)$
if and only if $S_{jk}$ is compact for $1 \le j \le k \le n+1$ and $S_{jk}$ is bounded  for $1 \le k < j \le n+1$. In other words, the 
operator matrix of $S \in \mathcal S(X_n)$ modulo $\mathcal K(X_n)$ is lower subtriangular and has  a $0$-diagonal.
 
 \begin{theorem}\label{nsubids2}
Let $X_n$ be the space from   \eqref{elem}, where we fix $n \in \mathbb N$ and 
$1 \le  p_1< \cdots<p_{n+1} \le  \infty$. Then the following properties hold: 
\begin{enumerate}
\item[(i)]  the quotient algebra $\mathcal S(X_n)/ \mathcal K(X_n)$ is $(n+1)$-nilpotent, and
\[
\overline{\mathcal S(X_n)^{n+1}} = \mathcal K(X_n),
\]

\smallskip

\item[(ii)] there is  $S \in \mathcal S(X_n)$ such that  $S^n  \notin \mathcal K(X_n)$,

\smallskip

\item[(iii)]  there is a closed subalgebra  $\mathcal M \subset \mathcal S(X_n)$
for which 
\[
\mathcal M \in \mathcal{SI}_{n+1}(\mathcal L(X_n)) \setminus \mathcal{SI}_{n}(\mathcal L(X_n)).
\]
\end{enumerate}
\end{theorem} 

\begin{proof}
(i)  We claim that the products 
\begin{equation}\label{prodn} 
S_{n+1} \cdots S_1 \in \mathcal K(X_n)
\end{equation}
whenever $S_j \in \mathcal S(X_n)$ for $j = 1,\ldots, n+1$. In particular, this will imply that  $\mathcal S(X_n)^{n+1} \subset \mathcal K(X_n)$, so 
 the  algebra $\mathcal S(X_n)/ \mathcal K(X_n)$ is $(n+1)$-nilpotent. Thus, 
$\overline{\mathcal S(X_n)^{n+1}} = \mathcal K(X_n)$ by Proposition \ref{propA}.(ii) 
 since $\overline{\mathcal S(X_n)^{n+1}}$ is a non-zero closed ideal of $\mathcal L(X_n)$
and $X_n$ has the A.P. 

By iterating \eqref{productofoperators} we obtain that for any $j, k \in \{1,\ldots,n+1\}$ the component $[S_{n+1} \cdots S_1]_{jk}$ 
of the product in \eqref{prodn}  is a finite sum of terms of  the form
\[
U_{n+1} \cdots U_1,
\]
where $U_r \in \mathcal S(\ell^{k_r},\ell^{k_{r+1}})$ and $k_r, k_{r+1} \in \{p_1,\ldots,p_{n+1}\}$ for any $r = 1, \ldots,n+1$.
Thus we pick  $k_1,\ldots, k_{n+2}$ from the set  $\{p_1,\ldots,p_{n+1}\}$ containing $n+1$ elements, so there are 
$r < s$ such that  $k_r = k_s$. Since the strictly singular operators $\mathcal S$ form an operator ideal we obtain that the partial product 
\[
U_{s-1} \cdots U_r \in \mathcal S(\ell^{k_r}) =  \mathcal K(\ell^{k_r}) 
\]
in view of  \eqref{prop3}. 
Thus $U_{n+1} \cdots U_1 \in \mathcal K(\ell^{k_1},\ell^{k_{n+2}})$. This shows that the component $[S_{n+1}\cdots S_1]_{jk}\in\mathcal K(\ell^{p_k},\ell^{p_j})$ for all $1\le j,k\le n+1$, so that \eqref{prodn} holds in view of \eqref{reprofoperator}.

\smallskip

(ii) Recall that $p_k < p_{k+1}$ for $k = 1,\ldots , n$, and let  $i_k$ be the corresponding inclusion map  $\ell^{p_k} \to \ell^{p_{k+1}}$. 
(If $p_{n+1} = \infty$, then $i_n$ is the inclusion map $\ell^{p_n} \to c_0$.) We define $S \in \mathcal L(X_n)$ by 
 \[
 S =  \sum_{k=1}^{n}J_{k+1}i_kP_k,
 \] 
 where $J_k$ and $P_k$ are the canonical inclusions, respectively projections, related to the component space $\ell^{p_k}$ of the 
  finite direct sum $X_n$  for  $k = 1,\ldots, n+1$. 
Property \eqref{prop1} implies that $S  \in \mathcal S(X_n)$. 
 The representation 
 \begin{equation}\label{092225}
 Sx = (0,i_1x_1,\ldots,i_nx_n), \quad x = (x_1,\ldots,x_{n+1}) \in X_n,
 \end{equation}
 of $S$ acting as a shift operator on the components of $X_n$  implies that 
 \[
 S^{n}x=(0,\ldots,0,i_n \cdots  i_1 x_1), \quad x\in X_n.
 \]
 Thus $P_{n+1}S^nJ_1$ is the non-compact inclusion  $\ell^{p_1} \to \ell^{p_{n+1}}$, so that
 \[
 S^n  \notin \mathcal K(X_n) = \overline{\mathcal S(X_n)^{n+1}} 
 \]
in view of  part (i). 
\smallskip

(iii) Let $Z_n = X_n \oplus X_n$.  According to  parts (i) - (ii) together with Theorem \ref{general} there is a closed subalgebra $\mathcal M_0 \subset \mathcal S(Z_n)$ such that 
\[
\mathcal M_0 \in \mathcal{SI}_{n+1}(\mathcal L(Z_n)) \setminus \mathcal{SI}_{n}(\mathcal L(Z_n)).
\]
Recall that $X \oplus X \approx X$ for  the spaces $X$ from $\{\ell^p: 1 \le p < \infty\} \cup \{c_0\}$. Thus there is a linear isomorphism
$U: Z_n \to X_n$, which induces a Banach algebra isomorphism 
\[
T \mapsto \psi(T) = UTU^{-1}, \quad \mathcal L(Z_n) \to \mathcal L(X_n).
\]
Note that  $\psi(\mathcal S(Z_n)) = \mathcal S(X_n)$.   Lemma \ref{BAiso1} below yields that the closed subalgebra $\mathcal M = \psi(\mathcal M_0) \subset \mathcal S(X_n)$ is the desired example associated to  the space $X_n$. 
(Note also that $\mathcal M$ will depend on the choice of  $U$.)
\end{proof}

Above we applied the  following fact, which we state for future  reference.

\begin{lemma}\label{BAiso1}
Let $U: Y \to Z$ be  a linear isomorphism between the Banach spaces $Y$ and $Z$.  Define $\theta: \mathcal L(Z) \to \mathcal L(Y)$
by $\theta(S) = U^{-1}SU$ for $S \in \mathcal L(Z)$.  Then
\begin{equation}\label{same}
\theta(\mathcal{SI}_n(\mathcal L(Z)))= \mathcal{SI}_n(\mathcal L(Y)), \quad 
\theta(\mathcal{ASI}_n(\mathcal L(Z))) = \mathcal{ASI}_n(\mathcal L(Y))
\end{equation} 
for $n \in \mathbb N$.
\end{lemma}

\begin{proof}
The map $\theta$ is a Banach algebra isomorphism $\mathcal L(Z) \to \mathcal L(Y)$, whose inverse is given by
$\theta^{-1}(T) = UTU^{-1}$ for $T \in \mathcal L(Y)$. 

Suppose that $\mathcal I \in \mathcal{SI}_n(\mathcal L(Z))$, and let
$\mathcal I = \mathcal J_n\subset\cdots\subset  \mathcal J_1\subset  \mathcal J_0 = \mathcal L(Z)$
be an associated chain of closed relative ideals. It follows that 
\[
\theta(\mathcal I) = \theta(\mathcal J_n)\subset\cdots\subset  \theta(\mathcal J_1) \subset  \theta(\mathcal J_0) = \mathcal L(Y)
\]
is a chain of closed relative ideals associated to $\theta(\mathcal I)$ in $\mathcal L(Y)$. 
This implies that  \[\theta(\mathcal{SI}_n(\mathcal L(Z))) \subset  \mathcal{SI}_n(\mathcal L(Y)).\]

The verifications of the remaining inclusions from \eqref{same} are  similar. 
\end{proof}

\begin{remarks}\label{rem2626}
(1) Parts (i) and (essentially) (ii) of Theorem \ref{nsubids2} were generalized in \cite[Theorem 1.1]{LW26} to finite direct sums of Baernstein, Schreier and $\ell^p$-spaces.
\smallskip

(2) Part (iii) of Theorem \ref{nsubids2} is sharp in the following sense: $\mathcal S(X_n)$ does not contain any non-trivial closed 
$m$-subideals of $\mathcal L(X_n)$ for $m>n+1$. 
In fact, if $\mathcal M\subset\mathcal S(X_n)$ is a closed $m$-subideal of $\mathcal L(X_n)$ for some $m>n+1$, then $\mathcal K(X_n)\subset \mathcal M$ by Proposition \ref{propA}. 
Thus 
\[
\overline{\mathcal S(X_n)^{n+1}} = \mathcal K(X_n)\subset \mathcal M
\]
in view of  Theorem \ref{nsubids2}.(i). Hence Lemma \ref{nsubpropv1}.(iii) implies that $\mathcal M\in \mathcal{SI}_{n+1}(\mathcal L(X_n))$, which
means that $\mathcal M\in \mathcal{SI}_{m-1}(\mathcal L(X_n))$ as $m-1\ge n+1$.

The subsequent Theorems \ref{nsubids3}  and \ref{nsubid}.(i)  are also sharp in a similar sense.
\end{remarks}

A central aim of this section is to construct an infinite decreasing sequence of non-trivial closed $n$-subideals in $\mathcal L(X)$, where $X$ is an infinite direct sum of $\ell^{p_j}$-spaces. 
This answers positively a query  of Niels Laustsen. We remark that it is significantly  easier to find 
a space $Z$ for which there are closed subideals $\mathcal K_n \in \mathcal{SI}_{n+1}(\mathcal L(Z)) \setminus \mathcal{SI}_{n}(\mathcal L(Z))$
for each $n \in \mathbb N$, see the proof of part (ii) of Theorem \ref{nsubid}. 
In the simple construction $Z$ fails the A.P., and the sequence   $(\mathcal K_n)_{n \in \mathbb N}$ does not have any monotonicity properties.

Let $(p_j)_{j\in \mathbb N}$ be any strictly increasing sequence in $[1,\infty)$.
We put $E = \ell^r$ for $r$ satisfying $\sup_j p_j \le r \le \infty$, where the notational convention is again that $\ell^\infty = c_0$.
The desired Banach space will be the $E$-direct sum 
\begin{equation}\label{direct}
X = \big(\bigoplus_{j=1}^\infty \ell^{p_j}\big)_E  \ .
\end{equation}
We will find a decreasing chain $(\mathcal M_n)$ of non-trivial closed $(n+1)$-subideals of $\mathcal L(X)$ with 
\[\mathcal K(X)\subset\mathcal M_n\subset \mathcal S(X)\] for all $n\in\mathbb N$. 
Such an infinite chain lies outside the scope of Theorem \ref{general}.
In particular, the quotient algebra $\mathcal S(X)/\mathcal K(X)$ is non-nilpotent in view of the finite shift operators from \eqref{092225}. 
This obstruction creates serious technical difficulties, which are resolved in the proofs of \eqref{claim1} and \eqref{claim2}.

 \begin{theorem}\label{nsubidchain}
Let $X$ be the space in  \eqref{direct}. Then there is a strictly decreasing chain
\[\mathcal  K(X)\subset\cdots\subset \mathcal   M_{n+1}\subset \mathcal  M_n\subset\cdots\subset \mathcal  M_0 = \mathcal  S(X)\subset\mathcal L(X),
\]
where $\mathcal M_{n}$ is a closed ideal of $\mathcal M_{n-1}$ for all $n\in\mathbb N$. Moreover, for each $n\in\mathbb N$, the closed  $(n+1)$-subideal  
\[
\mathcal M_n \in \mathcal{SI}_{n+1}(\mathcal L(X)) \setminus \mathcal{SI}_{n}(\mathcal L(X)).
\]
\end{theorem} 

\begin{proof}
 For each $n \in \mathbb N$ we consider the finite $E$-direct sum 
 \[
 X_n=\ell^{p_1}\oplus\cdots\oplus\ell^{p_{n+1}}.
 \]
 We use  $J_n:X_n\to X$ and $P_n:X\to X_n$ for the natural inclusions and the projections
 related to $X_n$.  
 
According to the proof of part (ii) of Theorem \ref{nsubids2}
there is   $S_n\in \mathcal S(X_n)$ such that $S_n^{n}\notin \mathcal K(X_n)$. 
Next, for each $n\in \mathbb N$ let $\theta_n:X_n\to X_n\oplus X_n$ be the linear isomorphism defined by 
\[
\theta_n(x_1,\ldots,x_{n+1}) := (\phi_1(x_1)_1,\ldots, \phi_{n+1}(x_{n+1})_1)+(\phi_1(x_1)_2,\ldots,\phi_{n+1}(x_{n+1})_2),
\]
where $\phi_k:\ell^{p_k}\to \ell^{p_k}\oplus \ell^{p_k}$, $x\mapsto (\phi_k(x)_1,\phi_k(x)_2)$ for $x \in \ell^{p_k}$ is a fixed linear  isomorphism
for each $k \in \mathbb N$.

We define  
\[
V_k=J_k\theta_k^{-1}\begin{bmatrix}
S_k&0\\0&0
\end{bmatrix}\theta_k P_k\in \mathcal S(X)
\]
for  $k \in \mathbb N$, see the diagram
 \[
\xymatrix{X \ar[rr]^{V_k} \ar[d]_{P_k}  && X\\
X_k \ar[d]_{\theta_k} & & X_k \ar[u]_{J_k}\\
X_k\oplus X_k \ar[rr]^{\begin{bmatrix}
S_k&0\\0&0
\end{bmatrix}} && X_k\oplus X_k\ar[u]_{\theta_{k}^{-1}}
}
\]
Let 
\begin{equation}\label{092325}
\mathcal  A = \mathcal  A(\{V_k: k \in \mathbb N\})
\end{equation}
be the subalgebra of $\mathcal S(X)$ generated by the set $\{V_k: k \in \mathbb N\}$.
Finally, for each $n\in\mathbb N\cup\{0\}$ we put 
\begin{equation}\label{chain}
\mathcal  M_n
=\overline{\mathcal  A +  \mathcal S(X)^{n+1}}.
\end{equation}

Part (ii) of Lemma \ref{nsubpropv1} implies that  
\[
\mathcal K(X)\subset\cdots\subset \mathcal   M_{n+1}\subset \mathcal  M_n\subset\cdots\subset \mathcal  M_0 = \mathcal  S(X)\subset\mathcal L(X)
\]
is chain of closed relative ideals. In particular, $\mathcal M_n\in \mathcal{SI}_{n+1}(\mathcal L(X))$
for $n \in \mathbb N$. Moreover, $\mathcal K(X)\subset \mathcal M_n$ for $n\in\mathbb N$ by Proposition \ref{propA}, since $X$ has the A.P.

 \smallskip
 
 The main step of the argument consists of establishing the following result, which also shows that the chain $(\mathcal M_n)$ is strictly decreasing.
 
 \smallskip
 
 \textit{Claim}. \textit{$\mathcal  M_n$ is not a closed  $n$-subideal of $\mathcal L(X)$}.
 
 \smallskip

Assume towards a contradiction that $\mathcal M_n\in\mathcal{SI}_n(\mathcal L(X))$. By Lemma \ref{newlemma} we have
\[
J_n\theta_n^{-1}\begin{bmatrix}
0&0\\S_n^n&0
\end{bmatrix}\theta_n P_n=\big(J_n\theta_n^{-1}\begin{bmatrix}
0&0\\ I_{X_n}&0
\end{bmatrix}\theta_n P_n \big)V_n^n\in \mathcal M_n
\]
as $V_n\in \mathcal M_n$. Above we applied  the identity 
$V_n^n = J_n\theta^{-1}_n\begin{bmatrix}
S_n^n&0\\0&0
\end{bmatrix}\theta_n P_n$.

Hence there are sequences $(T_r)\subset \mathcal A$ and $(W_r)\subset \mathcal S(X)^{n+1}$ such that 
\[
T_r+W_r\to J_n\theta_n^{-1}\begin{bmatrix}
0&0\\S_n^n&0
\end{bmatrix}\theta_n P_n
\] 
in $\mathcal S(X)$ as $r\to\infty$. 
It follows that 
\begin{equation}\label{contrad}
\theta_n P_n T_r J_n\theta_n^{-1}+\theta_n P_n W_r J_n\theta_n^{-1}\to \begin{bmatrix}
0&0\\S_n^n&0
\end{bmatrix}\end{equation}
in $\mathcal S(X_n \oplus X_n)$  as $r\to\infty$.

We will  establish that for each $n \in \mathbb N$  and $T\in \mathcal A$  there is an operator $U=U(T,n)\in \mathcal S(X_n)$ such that
\begin{equation}\label{claim1}
\theta_n P_n T J_n\theta_n^{-1}=\begin{bmatrix}
U&0\\0&0
\end{bmatrix}
\end{equation}
and that
\begin{equation}\label{claim2}
P_n A J_n\in \mathcal K(X_n)
\end{equation}
holds for all $A\in \mathcal S(X)^{n+1}$. Conditions \eqref{claim1} and \eqref{claim2} will then imply that 
\eqref{contrad} takes  the form
\[\begin{bmatrix}
U_r&0\\0&0
\end{bmatrix}+K_r\to\begin{bmatrix}
0&0\\S_n^n&0
\end{bmatrix} \textrm{ as } r \to \infty,
\]
where $U_r \in \mathcal S(X_n)$ and $K_r = \theta_n P_n W_r J_n\theta_n^{-1} \in \mathcal K(X_n\oplus X_n)$ for $r \in \mathbb N$.
In particular, above the operator norm convergence  as $r\to\infty$  of  the respective $(2,1)$-components  
yields that $S_n^n\in \mathcal K(X_n)$, which  contradicts  our original choice of $S_n$.
In the rest of the argument  we complete the proof  by showing that \eqref{claim1} and \eqref{claim2} hold.

\bigskip

\textit{Proof of \eqref{claim1}}. By definition \eqref{092325} and  linearity it is enough verify \eqref{claim1} for operators $T\in\mathcal A$ which have the form $T=V_{n_1}\cdots V_{n_k}$ where $n_1,\ldots, n_k\in\mathbb N$. 

Note that the inverses of $\theta_n$ satisfy
\[
\theta_n^{-1}:(x_1,\ldots, x_{n+1})+(y_1,\ldots,y_{n+1})\mapsto (\phi_1^{-1}(x_1,y_1),\ldots,\phi_{n+1}^{-1}(x_{n+1},y_{n+1}))
\]
for $(x_1,\ldots,x_{n+1}), (y_1,\ldots,y_{n+1}) \in X_n$.
For $t\ge s$ we let  $J_{t,s}:X_s\to X_t$ and $P_{s,t}:X_t\to X_s$ be the natural inclusion and projection maps. The following identities are straightforward to check:
\begin{align*}
J_s\theta_s^{-1} &=J_t\theta_t^{-1}(J_{t,s}\oplus J_{t,s}),\\
\theta_s P_s& =(P_{s,t}\oplus P_{s,t})\theta_t P_t
\end{align*}
and 
\[
(J_{t,s}\oplus J_{t,s})\begin{bmatrix}
S_s&0\\0&0
\end{bmatrix}(P_{s,t}\oplus P_{s,t})
 =\begin{bmatrix}
J_{t,s}S_sP_{s,t}&0\\0&0
\end{bmatrix}.
\]
Here $(P_{s,t}\oplus P_{s,t})(x,y) = (P_{s,t}x,P_{s,t}y)$ and $J_{t,s}\oplus J_{t,s}$ is defined in a similar manner.
By using these identities we obtain that
\begin{align*}
V_s&=J_s\theta^{-1}_s 
\begin{bmatrix}
S_s&0\\0&0
\end{bmatrix}\theta_s P_s\\
&=J_t\theta_t^{-1}(J_{t,s}\oplus J_{t,s})\begin{bmatrix}
S_s&0\\0&0
\end{bmatrix}(P_{s,t}\oplus P_{s,t})\theta_t P_t
\\
&=J_t\theta_t^{-1}\begin{bmatrix}
J_{t,s}S_sP_{s,t}&0\\0&0
\end{bmatrix}\theta_t P_t,
\end{align*}
where $J_{t,s}S_sP_{s,t} \in \mathcal S(X_t)$.

It follows that if $t\ge max\{r,s\}$, then both the products $V_r V_s$ and $V_sV_r$ have the form
\begin{equation}\label{te}
J_t\theta_t^{-1}\begin{bmatrix}
U&0\\0&0
\end{bmatrix}\theta_t P_t\end{equation}
for some $U\in \mathcal S(X_t)$. By iteration, any finite product $V_{n_1}\cdots V_{n_k}$ has the form \eqref{te} if $t\ge max\{n_1,\ldots, n_k\}$. 

Suppose next that $T=V_{n_1}\cdots V_{n_k}$,  where $n_1,\ldots ,n_k \in \mathbb N$. If $max\{n_1,\ldots,n_k\}\le n$, then  according to \eqref{te}
we have 
\[
T=J_n\theta_n^{-1}\begin{bmatrix}
U&0\\0&0
\end{bmatrix}\theta_{n} P_n
\]
for some $U\in \mathcal S(X_n)$, so 
$\theta_n P_n T J_n \theta_n^{-1}=\begin{bmatrix}
U&0\\0&0
\end{bmatrix}$ 
has the desired form \eqref{claim1}. 

On the other hand, if $s:=max\{n_1,\ldots,n_k\}>n$, then 
\[
T=J_s\theta_s^{-1}\begin{bmatrix}
U&0\\0&0
\end{bmatrix}\theta_s P_s\]
for some $U\in \mathcal S(X_s)$ by \eqref{te}. By using the simple identities
\[
\theta_s P_sJ_n\theta_n^{-1}=J_{s,n}\oplus J_{s,n}, \quad  \theta_n P_n J_s\theta_s^{-1}=P_{n,s}\oplus P_{n,s},
\]
we get that
\begin{align*}
\theta_n P_n T J_n\theta_n^{-1} & =\theta_n P_n (J_s\theta_s^{-1}\begin{bmatrix}
U&0\\0&0
\end{bmatrix}\theta_s P_s) J_n\theta_n^{-1}\\ 
& =(P_{n,s}\oplus P_{n,s})\begin{bmatrix}
U&0\\0&0
\end{bmatrix}(J_{s,n}\oplus J_{s,n}) \\
& = \begin{bmatrix}
P_{n,s}UJ_{s,n}&0\\0&0
\end{bmatrix}.
\end{align*}
Thus we also obtain the desired identity  \eqref{claim1} in the second  case since $P_{n,s}UJ_{s,n}\in \mathcal S(X_n)$.

\smallskip

\textit{Proof of \eqref{claim2}}.  We claim that   $P_n A J_n\in \mathcal K(X_n)$ for all $A\in \mathcal S(X)^{n+1}$.

\smallskip

By linearity we may assume that $A=A_1\cdots A_{n+1}$, where $A_i\in \mathcal S(X)$ for $i \in \{1,\ldots,n+1\}$.
Let $Q_k:X\to \ell^{p_k}$ and $q_k:X_n\to \ell^{p_k}$ be the natural projections, 
and $R_k:\ell^{p_k}\to X$ and $r_k:\ell^{p_k}\to X_n$ be the natural inclusion maps for $1 \le k \le n+1$. 
Thus $P_n=r_1Q_1+\ldots+r_{n+1}Q_{n+1}$ and $J_n=R_1q_1+\ldots +R_{n+1}q_{n+1}$,  so that
\[
P_n A J_n=\sum_{s,t =1}^{n+1}  r_t Q_t A R_s q_s .
\]
In order to verify \eqref{claim2} it will suffice to show that 
\begin{equation}\label{enoughnew}
 Q_t A R_s=Q_t A_1\cdots A_{n+1} R_s\in \mathcal K(\ell^{p_s},\ell^{p_t})
\end{equation} 
holds for all $1\le s, t \le n+1$. Note that \eqref{enoughnew} holds for $s\ge t$ by \eqref{prop1} and \eqref{prop2}, and thus we may assume that $1\le s<t\le n+1$. 

We will apply the following result from  \cite[Corollary 5.2]{L01} in order to verify \eqref{enoughnew}: 
If $U,V\in \mathcal  L(X)$ and $s, t \in\mathbb N$ then
\begin{equation}\label{matrixmult.new}
Q_tUVR_s =\sum_{k=1}^\infty Q_tUR_kQ_kVR_s\ , 
\end{equation}
where the series converges in the operator norm of $\mathcal L(\ell^{p_s},\ell^{p_t})$. 
Note that \cite[Corollary 5.2]{L01} (see also condition (ii) on \cite[page 166]{L01}) applies here. In fact, $\mathcal  L(E,\ell^{p_j})= \mathcal  K(E,\ell^{p_j})$ for all $j\in\mathbb N$ by Pitt's theorem \eqref{prop2} for $E = c_0$ or $E = \ell^r$ with $r \ge \sup_j p_j$, and the unit vector basis is a shrinking basis for the spaces $\ell^p$ with $1 < p < \infty$ and $c_0$.

Let $U_m=\sum_{k=1}^m R_kQ_k$ for all $m\in\mathbb N$, and define for all $r=1,\ldots,n$ and $m_1,\ldots,m_r\in\mathbb N$ the auxiliary operators
\[B_{(m_1,\ldots,m_r)}:=Q_t A_1U_{m_1}\cdots A_rU_{m_r}A_{r+1}A_{r+2}\cdots A_{n+1}R_s.\]
We first claim that for all $\varepsilon>0$ there are $m_1,\ldots, m_n\in\mathbb N$ such that
\begin{equation}\label{0922252}
||B_{(m_1,\ldots,m_n)}-T||<\varepsilon
\end{equation}
where $T=Q_t A_1\cdots A_{n+1}R_s$ is the operator in \eqref{enoughnew}. 

To see this let $\varepsilon>0$. By \eqref{matrixmult.new} (with $U=A_1$ and $V=A_2\cdots A_{n+1}$) there is $m_1\in\mathbb N$ such that $||B_{(m_1)}-T||<\varepsilon/n$. If $n\ge 2$, we continue by picking $m_2\in\mathbb N$ such that \[||B_{(m_1)}-B_{(m_1,m_2)}||<\varepsilon/n\] (here we again use \eqref{matrixmult.new} with $U=A_1 U_{m_1}A_2$ and $V=A_3\cdots A_{n+1}$). Assume that $2\le r\le n-1$ and we have picked $m_1,\ldots,m_r\in\mathbb N$ such that \[||B_{(m_1,\ldots,m_{k-1})}-B_{(m_1,\ldots,m_k)}||<\varepsilon/n\] 
for $k=2,\ldots,r$.
Next we use \eqref{matrixmult.new} (with $U=A_1U_{m_1}A_2U_{m_2}\cdots A_rU_{m_r}A_{r+1}$ and $V=A_{r+2}\cdots A_{n+1}$) to pick $m_{r+1}\in\mathbb N$ such that
\[||B_{(m_1,\ldots,m_r)}-B_{(m_1,\ldots,m_{r+1})}||<\varepsilon/n.\]
Hence we get \eqref{0922252} from the triangle inequality.

Next we note that
\begin{align*}
B_{(m_1,\ldots,m_n)}&=Q_t A_1U_{m_1}A_2U_{m_2}\cdots A_nU_{m_n} A_{n+1}R_s\\
&=\sum_{k_1=1}^{m_1}\cdots\sum_{k_n=1}^{m_n}Q_t A_1R_{k_1}Q_{k_1}A_2R_{k_2}Q_{k_2}\cdots A_nR_{k_n}Q_{k_n}A_{n+1}R_s.
\end{align*}
In order to show \eqref{enoughnew} it will be enough in view of \eqref{0922252} to verify that
\begin{equation}\label{2109}
Q_t A_1 R_{k_1}Q_{k_1}A_2 R_{k_2}Q_{k_2}\cdots A_n R_{k_n}Q_{k_n}A_{n+1} R_s\in\mathcal K(\ell^{p_s},\ell^{p_t})\end{equation}
holds for all  $k_1,\ldots,k_n\in\mathbb N$. 

If $k_r\ge t$ or $k_r\le s$ for some $r=1,\ldots,n$, then \eqref{prop2} - \eqref{prop3}  imply that \eqref{2109} holds. In fact, if $k_r\ge t$, then the subproduct
\[Q_tA_1\cdots R_{k_r}\in\mathcal K(\ell^{p_{k_r}},\ell^{p_t})\]
and thus \eqref{2109} holds.  The case $k_r\le s$ follows similarly by observing that
\[Q_{k_r}A_{r+1}\cdots R_s\in\mathcal K(\ell^{p_s},\ell^{p_{k_r}}).\]
 On the other hand, if $s<k_r<t$ for all $r=1,\ldots,n$, we must have $k_l=k_m$ for some $1\le l<m\le n$ since $\#(\{s+1,\ldots,t-1\})<n$ (recall that $1\le s<t\le n+1$). By \eqref{prop3} we have
\[Q_{k_l}A_{l+1}R_{k_{l+1}}Q_{k_{l+1}}\cdots A_{m}R_{k_m}\in\mathcal K(\ell^{p_{k_l}})\]
which again implies \eqref{2109}.

As pointed out above this establishes the second claim \eqref{claim2}. 
Altogether we have completed the argument that 
$\mathcal M_n \notin \mathcal{SI}_{n}(\mathcal L(X))$, and consequently  that of Theorem \ref{nsubidchain}.
\end{proof}

\begin{remarks}
(1) The result of Theorem \ref{nsubidchain} also holds for 
$Y = \big(\bigoplus_{j=1}^\infty \ell^{p_j}\big)_{\ell^r}$,
where $(p_j)$ is any strictly increasing sequence in $(1,\infty)$ and $1 \le r < p_1$.
In this case condition (i) from  \cite[page 166]{L01}  is satisfied by 
\eqref{prop2}, so that  the convergence formula \eqref{matrixmult.new} from \cite[Corollary 5.2]{L01} is also valid in $\mathcal L(Y)$.
\smallskip

(2) Let $Z=\big(\bigoplus_{p\in P} \ell^{p}\big)_{\ell^2}$ where $P \subset [1,\infty)$ is countably infinite. Earlier Porta  showed that the class of closed ideals $\mathcal I$ of $\mathcal L(Z)$, 
for which $\mathcal I \not\subset \mathcal S(Z)$, has a very complicated structure, see the proof of part (ii) of \cite[Proposition]{P69}.
\end{remarks}

Next we return to the setting of Theorem \ref{general} and include a variant of Theorem \ref{nsubids2} for finite sums of different $p$-James spaces. The underlying spaces are quasi-reflexive 
and the reference ideals $\mathcal I$ in the application of 
Theorem \ref{general} can  be chosen differently from Theorem \ref{nsubids2}. (See  Remarks \ref{jamesvers} for further comments.)

Let $1 < p < \infty$. The $p$-James space  $J_p$ consists of the scalar-valued sequences $x = (x_j)$ for which $\lim_{j\to\infty} x_j = 0$ and 
the $p$-variation norm 
\begin{equation}\label{jp}
\Vert x \Vert_{J_{p}} = \sup \{ \big(\sum_{k=1}^n \vert x_{j_{k+1}} - x_{j_{k}}\vert^p\big)^{1/p}: 1 \le j_1 < \cdots < j_{n+1}, n \in \mathbb N\}
\end{equation}
is finite.  
It is known that $J_p$ has codimension 1 in $J_p^{**}$, in fact $J_p^{**} = J_p \oplus \mathbb K e$, where $e = (1,1,1,\ldots) \in J_p^{**}$.

Let  $n \in \mathbb N$ and $1 <  p_1<p_2<\cdots<p_{n+1} <  \infty$. We will consider the max-normed direct sums  
\begin{equation}\label{elem2}
Y_n = \bigoplus_{j=1}^{n+1} J_{p_{j}}. 
\end{equation}

Let $\mathcal W(X,Y)$ denote the class of weakly compact operators $X \to Y$ for Banach spaces
$X$ and $Y$. The class  $\mathcal W$ is a closed Banach operator ideal, so that $\mathcal W(X)$ is a closed ideal of $\mathcal L(X)$ for any $X$.

We  will require the following properties of the spaces $J_p$ and their bounded operators:  
\smallskip

(i) For $1<p<\infty$ we have $\mathcal L(J_p) =  span(I_{J_p}) + \mathcal W(J_p)$ and
\begin{equation}\label{james1}
 \mathcal S(J_p) = \mathcal K(J_p) \varsubsetneq \mathcal W(J_p),
\end{equation}
see \cite[p. 344]{LW89} and \cite[Proposition 4.9]{L02}. Moreover, there is a complemented subspace $R_p \subset J_p$ such that
\begin{equation}\label{james5}
R_p \approx \ell^p,
\end{equation}
see e.g.  \cite[Corollary 4.7]{L02}.
\smallskip

(ii) For $1 < p < q < \infty$  the inclusion map $i_{p,q}: J_p \to J_q$ is not weakly compact and 
\begin{equation}\label{james2}
\mathcal L(J_p,J_q)= span(i_{p,q}) +  \mathcal W(J_p,J_q),
\end{equation}
see  \cite[p. 344]{LW89}. In addition, 
\begin{equation}\label{james4}
\mathcal L(J_p,J_q) = \mathcal S(J_p,J_q)
\end{equation} since the spaces $J_p$ and $J_q$ are totally incomparable, which follows from \cite[Corollary 4.7]{L02}.

Let $Z$ be a Banach space. In the following results we use the common notation $\mathcal I(Z)$ for the closed ideal of $\mathcal L(Z)$ consisting of the operators $Z\to Z$ which belong to the closed Banach operator ideal $\mathcal I=\mathcal S\cap\mathcal W$ or $\mathcal I=\mathcal S$.

 \begin{theorem}\label{nsubids3}
Let  $n \in \mathbb N$ and $Y_n$  be the direct sum space from \eqref{elem2}, where $1 <  p_1< \cdots<p_{n+1} <   \infty$. If
$\mathcal I(Y_n) =  \mathcal S(Y_n) \cap \mathcal W(Y_n)$ or $\mathcal I(Y_n) =  \mathcal S(Y_n)$, then
\begin{enumerate}
\item[(i)]  the quotient algebra $\mathcal I(Y_n)/ \mathcal K(Y_n)$ is $(n+1)$-nilpotent, and 
\[
\overline{\mathcal I(Y_n)^{n+1}} = \mathcal K(Y_n),
\]

\smallskip

\item[(ii)] there is  $T \in \mathcal I(Y_n)$ for which $T^n  \notin \mathcal K(Y_n)$, 

\smallskip

\item[(iii)]  for $Z_n = Y_n \oplus Y_n$ there is a closed subalgebra  $\mathcal M \subset \mathcal I(Z_n)$
such that 
\[
\mathcal M \in \mathcal{SI}_{n+1}(\mathcal L(Z_n)) \setminus \mathcal{SI}_{n}(\mathcal L(Z_n)).
\]
\end{enumerate}
\end{theorem} 

\begin{proof}  The argument follows the outline from Theorem \ref{nsubids2}.  Let $P_k$ and $I_k$ denote the canonical projection and  inclusion 
related to the component $J_{p_k}$ of $Y_n$ for $k=1,\ldots,n+1$.

(i) This is a  modification of the pigeon-hole argument used in part (i) of Theorem \ref{nsubids2}. One requires the additional facts that
\[
\mathcal S(J_{p_r}) = \mathcal S(J_{p_r}) \cap \mathcal W(J_{p_r}) = \mathcal K(J_{p_r}) 
\]
for $1 \le r \le n+1$  in view of  \eqref{james1}, where $\mathcal S \cap \mathcal W$ is an operator ideal. Recall further that the spaces 
$J_p$ have a Schauder basis, so $Y_n$ has the A.P.

\smallskip

(ii)  For $\mathcal I(Y_n)=\mathcal S(Y_n) \cap \mathcal W(Y_n)$ we use \eqref{james5} to pick a complemented subspace $R_{p_k} \subset J_{p_k}$ such that 
$R_{p_k} \approx \ell^{p_k}$ for  $k = 1, \ldots, n+1$. Fix a linear isomorphism $U_k: R_{p_k} \to \ell^{p_k}$, and
let $q_k: J_{p_k} \to R_{p_k}$ be a projection and $j_k$ the inclusion map $R_{p_k} \to  J_{p_k}$, so that $q_kj_k = I_{R_{p_{k}}}$
 for $k = 1,\ldots, n+1$. We define 
 \[
 r_k = j_{k+1}U_{k+1}^{-1}i_kU_kq_k \in \mathcal L(J_{p_k},J_{p_{k+1}}),
 \]
 where $i_k: \ell^{p_k} \to \ell^{p_{k+1}}$ is the inclusion map  for $k = 1,\ldots,n$. 
 \[
\xymatrix{J_{p_k} \ar[rr]^{r_k} \ar[d]_{q_k}  && J_{p_{k+1}}\\
R_{p_k} \ar[d]_{U_k} & & R_{p_{k+1}} \ar[u]_{j_{k+1}}\\
\ell^{p_k}  \ar[rr]^{i_k} && \ell^{p_{k+1}}\ar[u]_{U_{k+1}^{-1}}
}
\]
Recall that
$r_k \in  \mathcal S(J_{p_k},J_{p_{k+1}}) \cap \mathcal W(J_{p_k},J_{p_{k+1}})$ 
by the reflexivity of $\ell^{p_k}$ and the total incomparability of $\ell^p$ and $\ell^q$ for $p \neq q$.
Hence 
 \[
T=\sum_{k=1}^{n}I_{k+1}r_kP_k \in \mathcal S(Y_n) \cap \mathcal W(Y_n).
\] 
By iteration we get that 
\[
T^nx = (0,\ldots,0,r_n \cdots r_1x_1),\quad x = (x_1,\ldots,x_{n+1}) \in Y_n.
\]
It follows that  $P_{n+1}T^nI_1 = r_n \cdots  r_1 \notin \mathcal K(J_{p_1},J_{p_{n+1}})$, 
as the restriction  
\[
(r_n \cdots r_1)_{|R_{p_{1}}} = j_{n+1}U_{n+1}^{-1}(i_n\cdots i_1)U_1
\] 
is up to linear isomorphisms the inclusion map $\ell^{p_1} \to \ell^{p_{n+1}}$.
Conclude that $T^n \notin \mathcal K(Y_n)$. 

Clearly $T \in \mathcal S(Y_n) \cap \mathcal W(Y_n)$ also works for $\mathcal I(Y_n)=\mathcal S(Y_n)$.
(The choice  
\[
S=\sum_{k=1}^{n}I_{k+1}i_{p_k,p_{k+1}}P_k \in \mathcal S(Y_n)
\] 
is here a simpler one,  since the inclusion maps $i_{p_k,p_{k+1}}:  J_{p_k}\to J_{p_{k+1}}$ are 
strictly singular for $k=1,\ldots,n$ and $i_{p,q} \notin \mathcal W(J_p,J_q)$ for $q>p$ by \eqref{james2}.)

\smallskip

Finally,  (iii)  follows immediately  from the proof of Theorem \ref{general} and parts (i) - (ii).
\end{proof}

\begin{remarks}\label{jamesvers}
(1) It is known  that $\mathcal S(Y_n) \cap\mathcal W(Y_n)\subsetneq \mathcal S(Y_n)$, so the two choices for $\mathcal I$ in Theorem \ref{nsubids3} are different. In fact,
the inclusion maps $i_{p_r,p_s}:  J_{p_r}\to J_{p_s}$  extend to strictly singular non-weakly compact operators on $Y_n$  for $1\le r<s\le n+1$ in view of  \eqref{james2}  and \eqref{james4}. 
\smallskip

(2) Theorem \ref{general} cannot be applied to the closed ideal $\mathcal I(Y_n)=\mathcal W(Y_n)$, since $\mathcal W(Y_n)^k = \mathcal W(Y_n)$ for all $k\ge 2$. 
The reason is that $\mathcal W(Y_n)$ has a bounded left approximate identity, that is, there is a bounded net $(V_\alpha)\subset \mathcal W(Y_n)$ such that 
\begin{equation}\label{092725}
\lim_\alpha V_\alpha V=V
\end{equation}
 for all $V\in\mathcal W(Y_n)$. Hence the Cohen-Hewitt factorisation theorem, see e.g. \cite[Corollary 2.9.26]{D00}, implies that $\mathcal W(Y_n)^2=\mathcal W(Y_n)$. The fact \eqref{092725} is seen by combining \cite[Theorem 2.2 and Proposition 2.5]{OT05} with the comment before \cite[Problem 2.4]{OT05} and \cite[Proposition 5.3]{OT05}. In particular, 
 this demonstrates that the choice of the closed reference ideal $\mathcal I$ is essential in the applications of Theorem \ref{general}.
 
\smallskip

(3)  It is not difficult to check that $dim(Y_n^{**}/Y_n) = n+1$, so $Y_n$ are quasi-reflexive spaces. This implies that $Y_n \oplus Y_n \not\approx Y_n$, see e.g. \cite{BP60}.
\end{remarks}

\smallskip

We conclude this section by determining the precise length of the non-trivial classes $\mathcal{SI}_n(\mathcal L(X_k))$ for the Tarbard spaces. 
Recall that Tarbard \cite{Ta12a}, \cite{Ta12}  constructed real Banach spaces $X_k$ for $k \ge 2$, such that  $X_k$ has a Schauder basis,
and $\mathcal L(X_k)$ has relatively few operators: there is a strictly singular operator $S \in \mathcal S(X_k) \setminus \mathcal K(X_k)$ 
such that $S^{k-1} \notin \mathcal K(X_k)$ and $S^k = 0$, and 
every $U \in \mathcal L(X_k)$ has the unique representation
\begin{equation}\label{bded1}
U = \alpha I_{X_{k}} + \sum_{j=1}^{k-1} \alpha_j S^j + T,
\end{equation}
where $\alpha, \alpha_1,\ldots, \alpha_{k-1} \in \mathbb R$ and $T \in \mathcal K(X_k)$. This implies, see \cite[Theorem 2.1]{Ta12},  that 
the non-zero closed ideals of $\mathcal L(X_k)$ form the chain 
\begin{equation}\label{idchain1}
\mathcal K(X_k) \varsubsetneq [S^{k-1}] \varsubsetneq [S^{k-2}] \varsubsetneq \ldots  \varsubsetneq [S^{2}]
\varsubsetneq  [S]  = \mathcal S(X_k) \varsubsetneq \mathcal L(X_k).
\end{equation}
Here $[S^j]$ denotes the (closed) ideal of $\mathcal L(X_k)$ generated by the operator $S^j$ for $j = 1, \ldots, k-1$, where 
\begin{equation}\label{sj1}
[S^j] = span(S^j,\ldots,S^{k-1}) + \mathcal K(X_k). 
\end{equation}
according to  \eqref{bded1}. In particular, the quotient $\mathcal L(X_k)/\mathcal S(X_k)$ is 1-dimensional.
We will require the following multiplication rules  in $\mathcal L(X_k)$ for $k \ge 2$. 

\begin{lemma}\label{tar}
Let $U,V \in \mathcal L(X_k)$ for $k \ge 2$.
 If $U\in [S^l]$ and $V\in [S^m]$, where $l, m  \in \{1, \ldots, k-1\}$, then
\begin{equation}\label{prod3}
UV \in [S^{l+m}] \  \text{ if } l+m<k, \quad UV \in  \mathcal K(X_k) \ \text{ if } l+m\ge k.
\end{equation}
\end{lemma}

\begin{proof}
By \eqref{bded1} we write $U  = \sum_{r=l}^{k-1} a_r S^r+ R_1$ and  $V  = \sum_{s=m}^{k-1} b_s S^s+ R_2$,
where  $R_1, R_2 \in \mathcal K(X_k)$.  If $l+m < k$  then we get  from $S^k = 0$ that 
\[
UV =  \sum_{u= 0}^{k-1-(l+m)} \Big(\sum_{t=0}^u a_{l+t}b_{m+u-t}\Big) S^{l+m+u} + R  \in  [S^{l+m}],
\]
where $R := \Big(\sum_{r=l}^{k-1} a_r S^r\Big)R_2 + R_1\Big(\sum_{s=m}^{k-1} b_s S^s\Big) + R_1R_2 \in \mathcal K(X_k)$.
Moreover, if $l+m \ge k$, then  $UV \in \mathcal K(X_k)$ since $(\sum_{r=l}^{k-1} a_r S^r)(\sum_{s=m}^{k-1} b_s S^s) = 0$
in view of the fact that $S^k = 0$.
\end{proof}

 It is noted in \cite{TW25} that $\mathcal{SI}_2(\mathcal L(X_k)) = \mathcal{SI}_1(\mathcal L(X_k))$ 
 for $k=2$ and $k=3$,  and the classes  $\mathcal{SI}_2(\mathcal L(X_k))$ are completely characterized in \cite[Theorems 2.4 and 2.6]{TW25}
for $k \ge 4$. These results are completed as follows.
 
 \begin{theorem}\label{tarbard3}
Let $Y$ be the Tarbard space $X_{2n}$ or $X_{2n+1}$, where $n\ge 2$. Then
\[
\mathcal{SI}_1(\mathcal L(Y))\subsetneq \cdots\subsetneq \mathcal{SI}_{n-1}(\mathcal L(Y))\subsetneq \mathcal{SI}_{n}(\mathcal L(Y))=\mathcal{SI}_{n+1}(\mathcal L(Y))=\cdots
\]  
\end{theorem}
  
\begin{proof}
By the comments following \eqref{strict} it will be enough to verify that
\begin{itemize}
\item[(i)] $\mathcal{SI}_{n-1}(\mathcal L(Y))\subsetneq \mathcal{SI}_n(\mathcal L(Y))$,

\smallskip

\item[(ii)] $\mathcal{SI}_{n}(\mathcal L(Y))=\mathcal{SI}_{n+1}(\mathcal L(Y))$.
\end{itemize}

Let $S \in \mathcal S(Y)$ be the operator constructed by Tarbard \cite{Ta12},  for which $S^{2n-1} \notin \mathcal K(Y)$ and $S^{2n+1} = 0$.
(For $Y=X_{2n}$ we also have $S^{2n}=0$, but this fact will play no explicit role here.)

Towards (i) we define 
\[
\mathcal M= span(S^{2},S^4,\ldots,S^{2n}) + \mathcal K(Y),
\] 
which is a closed subalgebra of $[S^2]$. 
It follows by iteration from \eqref{prod3} and \eqref{sj1} that 
\begin{equation}\label{7925a}
[S^2]^n\subset  span(S^{2n}) +  \mathcal K(Y) \subset \mathcal M.
\end{equation} 
Hence Lemma \ref{nsubpropv1}.(iii) yields that $\mathcal M\in \mathcal{SI}_n(\mathcal L(Y))$.
The fact  that $\mathcal M\notin \mathcal{SI}_{n-1}(\mathcal L(Y))$ follows directly from Lemma \ref{newlemma} since 
$S \cdot (S^2)^{n-1}=S^{2n-1} \notin\mathcal M$ in view of  \eqref{bded1}.

\smallskip

(ii) We have $\mathcal{SI}_{n}(\mathcal L(Y)) \subset \mathcal{SI}_{n+1}(\mathcal L(Y))$ by  definition. 
 Conversely, suppose that  $\mathcal J\in \mathcal{SI}_{n+1}(\mathcal L(Y))$. Since $\{0\}\in \mathcal{SI}_{n}(\mathcal L(Y))$ we may assume that $\mathcal J\neq\{0\}$. Let
\[
\mathcal J=\mathcal J_{n+1}\subset\cdots\subset\mathcal J_1\subset\mathcal L(Y)
\]
be an associated  chain of closed relative ideals. Recall that $\mathcal K(Y)\subset \mathcal J$ by Proposition \ref{propA} as $Y$ has the A.P. If $\mathcal J_1=\mathcal L(Y)$, 
then the chain $\mathcal J=\mathcal J_{n+1}\subset\cdots\subset\mathcal J_2\subset\mathcal L(Y)$ consists of closed relative ideals, 
which means that $\mathcal J\in \mathcal{SI}_{n}(\mathcal L(Y))$. Thus we may also assume that $\mathcal J_1\subsetneq\mathcal L(Y)$.

If $\mathcal J_1=[S]=\mathcal S(Y)$, then $\mathcal J_2$ is in fact a closed ideal of $\mathcal L(Y)$, so that $\mathcal J\in \mathcal{SI}_n(\mathcal L(Y))$. Namely, suppose that 
$V \in \mathcal J_2$ and $U\in\mathcal L(Y)$ are arbitrary. Note that $U = \alpha I_Y + T$, where $T \in [S]$ and $\alpha\in\mathbb R$ (recall that $\mathcal L(Y)/\mathcal S(Y)$ is 1-dimensional). 
Hence $VU =  \alpha V + VT \in \mathcal J_2$ and  $UV =  \alpha V + TV \in \mathcal J_2$, so that  $\mathcal J_2$  is an ideal of  $\mathcal L(X)$.

Thus we may assume that $\mathcal J_1\neq [S]$, whence  $\mathcal J_1\subset[S^2]$ by \eqref{idchain1}.
Observe next that if $\mathcal J\subset[S^3]$, then we obtain  from \eqref{prod3}  that  
\[
[S^3]^n\subset \mathcal K(Y)\subset\mathcal J
\]
as $3n\ge 2n+1$. 
It follows again from Lemma  \ref{nsubpropv1}.(iii) that  $\mathcal J\in \mathcal{SI}_n(\mathcal L(Y))$.

On the other hand, if $\mathcal J\not\subset[S^3]$ then by \eqref{sj1} there is an operator 
\[
T=\sum_{j=2}^{2n}a_jS^j+K_0\in \mathcal J,
\] 
where $a_2\neq 0$ and $K_0 \in \mathcal K(Y)$, since $\mathcal J\subset\mathcal J_1\subset[S^2]$. By a similar calculation 
as in the proof of \eqref{prod3} we get that 
\[
T^n=a_2^n S^{2n}+K\in \mathcal J
\]
for some $K\in \mathcal K(Y)$, and thus $S^{2n}\in \mathcal J$ by linearity. It follows that
\[
[S^2]^n\subset span(S^{2n}) + \mathcal K(Y) \subset \mathcal J,
\] 
where the first inclusion was observed in \eqref{7925a}.
Lemma  \ref{nsubpropv1}.(iii) yields once more that $\mathcal J\in \mathcal{SI}_n(\mathcal L(Y))$.
This concludes the argument.
\end{proof}

Theorem \ref{general} can also be applied to the direct sum $X_k \oplus X_k$. This setting differs from Theorem \ref{tarbard3}, since 
 $X_k \oplus X_k \not\approx X_k$ for $k \ge 2$ as the Tarbard spaces $X_k$ are hereditarily indecomposable by construction in \cite[Theorem]{Ta12}.

\medskip

\begin{example}\label{tarbardtoo}
Let $Z_n := X_{n+1} \oplus X_{n+1}$ for $n \in \mathbb N$, where $X_{n+1}$ is the Tarbard space. Then 
there is a closed subalgebra $\mathcal M\subset \mathcal S(Z_n)$ such that 
\[
\mathcal M \in \mathcal{SI}_{n+1}(\mathcal L(Z_n)) \setminus \mathcal{SI}_{n}(\mathcal L(Z_n)).
\]
In fact, in order to apply Theorem \ref{general} one requires 
the above operator  $S \in \mathcal S(X_{n+1})$,  for which $S^{n} \notin \mathcal K(X_{n+1})$ and $S^{n+1} = 0$, as well as the equality 
\begin{equation}\label{niltarbard1}
\overline{\mathcal S(X_{n+1})^{n+1}} = \mathcal K(X_{n+1}).
\end{equation}
This holds since  $V_1 \cdots V_{n+1} \in \mathcal K(X_{n+1})$ for any $V_1,\ldots,V_{n+1} \in \mathcal S(X_{n+1})$ by an iteration of  formula \eqref{prod3}, 
so \eqref{niltarbard1} follows as $X_{n+1}$ has the A.P.

\end{example}

%%% 

\section{Closed $n$-subideals within $\mathcal K(X)$ for $X$ failing the A.P.}\label{SectionnotAP}

%%%

The non-trivial closed subideals of higher order in Section \ref{nsubs} are defined on spaces $X$ which have the A.P., where 
$\mathcal K(X)$ is the smallest non-zero subideal. 
\cite[Section 2]{TW23} contains  examples of non-trivial $2$-subideals inside the compact operators, which raises 
the question whether there are spaces $X$ (without the A.P.)
that allow non-trivial closed $n$-subideals $\mathcal J \in \mathcal{SI}_{n}(\mathcal L(X))$ for $n \ge 3$ such that $\mathcal A(X) \varsubsetneq \mathcal J \varsubsetneq  \mathcal K(X)$.
It turns out in Theorem \ref{nsubid} and Proposition \ref{nsubidqn} that this is possible, though more sophisticated concepts and results are  involved.

Let $X$ and $Y$ be Banach spaces and $p \in [1,\infty)$. 
Recall from \cite{PP69} that $T \in \mathcal L(X,Y)$ is a
\textit{quasi $p$-nuclear} operator, denoted $T \in \mathcal{QN}_p(X,Y)$, if there is a strongly $p$-summable sequence $(x_k^*)$ in $X^*$ such that 
\begin{equation}\label{qnp}
\Vert Tx\Vert \le \Big(\sum_{k=1}^\infty \vert x_k^*(x)\vert^p\Big)^{1/p}, \quad x \in X.
\end{equation}
It is known \cite[Section 4]{PP69} that $(\mathcal{QN}_p, \vert \cdot \vert_p)$ defines a Banach operator ideal, where the 
complete ideal  norm is given by 
\[
\vert T\vert_p = \inf\Big\{ \Big(\sum_{k=1}^\infty \Vert x_k^*\Vert^p\Big)^{1/p}:   (x_k^*)  \textrm{ satisfies  } \eqref{qnp}\Big\}.
\]

Let $Z$ be any Banach space. We will require the monotonicity and the H\"{o}lder properties of the classes  $\mathcal{QN}_p$, that is, 
\begin{equation}\label{mono} 
\mathcal{QN}_p(Z)\subset\mathcal{QN}_q(Z) \textrm{ and } \Vert \cdot \Vert \le \vert \cdot \vert_q \le \vert \cdot \vert_p
\end{equation}
 for $p<q$ by \cite[Satz 21 and 24]{PP69}, and for $1/r=1/p+1/q \le 1$ one has 
\begin{equation}\label{hol} 
\textrm{ if } S\in\mathcal{QN}_p(Z)  \textrm{ and } T\in\mathcal{QN}_q(Z),  \textrm{ then } ST\in \mathcal{QN}_{r}(Z), 
 \end{equation}
 see \cite[Satz 48]{PP69}. Moreover, $\mathcal{QN}_p(Z) \subset \mathcal K(Z)$ for any $p$ by \cite[Satz 25]{PP69}, and 
 \begin{equation}\label{qnapp}
 \mathcal{QN}_2(Z) \subset \mathcal A(Z),
  \end{equation}
 see \cite[Remarks 3.2.(ii)]{W23} for references to the ingredients of the argument.
  
The following theorem contains the central result of this section.  
It makes use of a closed subspace of $c_0$ and an associated quasi $p$-nuclear operator from \cite[Section 4]{W23}, 
which in turn depend on constructions of Davie \cite{D75} of Banach spaces without the 
A.P.  and a factorization result of Reinov \cite[Lemma 1.1]{R82}. 
Part (i) of  the theorem produces for $n = 1$ a closed subspace $Z_1 \subset c_0$ and a non-trivial closed $2$-subideal $\mathcal I$ of $\mathcal L(Z_1)$, which 
differs from the examples in \cite{TW23}, \cite{TW25}. In part (i) the closed subspaces $Z_n \subset c_0$ and 
$\mathcal M_{n} \in \mathcal{SI}_{n+1}(\mathcal L(Z_n))$ 
depend on $n \in \mathbb N$, but in (ii) we lift the subideals from $\mathcal L(Z_n)$ to $\mathcal L(Z)$ for the direct sum $Z = \big(\bigoplus_{n = 1}^{\infty} Z_n\big)_{c_0}$.

 \begin{theorem}\label{nsubid}
 (i)  Fix $n \in \mathbb N$, and assume that  $2n <  p \le 2(n+1)$. 
  Then  there is a closed subspace $Z_n \subset c_0$ without the A.P.  and a closed subalgebra  $\mathcal M_{n}$ of $\overline{\mathcal{QN}_p(Z_n)}$ such that 
  \[
  \mathcal M_{n} \in \mathcal{SI}_{n+1}(\mathcal L(Z_n)) \setminus \mathcal{SI}_{n}(\mathcal L(Z_n)).
  \]

(ii) Let $Z = \big(\bigoplus_{n = 1}^{\infty} Z_n\big)_{c_0}$. Then  
 \[
 \mathcal{SI}_{n}(\mathcal L(Z)) \varsubsetneq  \mathcal{SI}_{n+1}(\mathcal L(Z)) 
 \]
 for all $n \in \mathbb N$.
 \end{theorem}
 
 \begin{proof}
(i) Fix $n \in \mathbb N$ and let  $p \in (2n, 2(n+1)]$. According to \cite[Proposition 4.3]{W23} there is a closed subspace $X_n \subset c_0$ together with 
$S \in\mathcal{QN}_p(X_n)$ such that $S^n\notin \mathcal A(X_n)$. 
By construction  $X_n$ fails the  A.P.  

In order to apply Theorem \ref{general} we require the following observation, which is essentially contained in \cite[Proposition 4.1 and Remarks 4.2.(ii)]{W23}:
if $2n <  p \le 2(n+1)$, then
\begin{equation}\label{powers1} 
\overline{\mathcal{QN}_p(Y)^{n+1}} = \mathcal A(Y)
\end{equation}
holds for any Banach space $Y$.
In fact, the H\"older property \eqref{hol} together with  \eqref{mono} and \eqref{qnapp} imply  that
\begin{equation*}\label{qnhol1}
\mathcal{QN}_p(Y)^{n+1}  \subset \mathcal{QN}_{p/(n+1)}(Y) \subset \mathcal{QN}_2(Y)  \subset \mathcal A(Y),
\end{equation*}
as $p/(n+1) \le 2$ by assumption. Since $\mathcal F(Y) \subset \mathcal{QN}_p(Y)^{n+1}$ we obtain 
\eqref{powers1} by passing to the closures. 

Hence the preceding operator  $S \in\mathcal{QN}_p(X_n)$  satisfies $S^n \notin \overline{\mathcal{QN}_p(X_n)^{n+1}}$  by  \eqref{powers1}. By Theorem \ref{general} there is a closed $(n+1)$-subideal 
\[
\mathcal M_{n} \in \mathcal{SI}_{n+1}(\mathcal L(Z_n)) \setminus \mathcal{SI}_{n}(\mathcal L(Z_n)),\]
where $Z_n=X_n\oplus X_n \subset c_0 \oplus c_0 \simeq  c_0$ (isometric isomorphism).  Thus $Z_n \subset c_0$ is a closed subspace that  fails the A.P. Note that by \eqref{nsubgen} we have
\begin{equation}\label{lastideal2}
\mathcal M_{n}= span(T,\ldots,T^{n})+ \overline{\mathcal{QN}_p(Z_n)^{n+1}}\subset\overline{\mathcal{QN}_p(Z_n)},
\end{equation}
where \[
 T=
 \begin{bmatrix}
 S&0\\
0&0
\end{bmatrix}\in\begin{bmatrix}
\mathcal{QN}_p(X_n)&\mathcal{QN}_p(X_n)\\
\mathcal{QN}_p(X_n)&\mathcal{QN}_p(X_n)
\end{bmatrix}=\mathcal{QN}_p(Z_n).
\]
Here the latter equality follows from the operator ideal property of $\mathcal{QN}_p$.

\smallskip

(ii) Let $J_k: Z_k \to Z$ and $P_k: Z \to Z_k$ denote 
the canonical inclusions, respectively the canonical projections associated to $Z_k$ for $k\in\mathbb N$.

For $n\in\mathbb N$ pick $p_n\in(2n,2(n+1)]$ and let $T_n =
 \begin{bmatrix}
 S_n&0\\
0&0
\end{bmatrix} \in \mathcal{QN}_{p_{n}}(Z_n)$ be the operator from  the proof of part (i).
 (Note that the operators $T_n$ and $S_n$ as well as $p_n$ depend on $n$  in that argument, 
 even though the  dependence was not displayed explicitly.)  
Consider
 \[
 R_n = J_nT_nP_n \in \mathcal{QN}_{p_{n}}(Z)
 \]
for all $n\in\mathbb N$  and put 
 \[
\mathcal  K_{n} := span(R_n,\ldots, R_n^n) + \overline{\mathcal{QN}_{p_n}(Z)^{n+1}}.
 \]
 
\textit{Claim}.  The closed subalgebra $\mathcal K_{n}$ of $\mathcal L(Z)$  satisfies 
 \[
\mathcal K_{n}  \in  \mathcal{SI}_{n+1}(\mathcal L(Z)) \setminus \mathcal{SI}_{n}(\mathcal L(Z)) 
 \]
for all $n\in\mathbb N$.
 
Firstly, note that $\mathcal K_{n} \in  \mathcal{SI}_{n+1}(\mathcal L(Z))$ by Corollary \ref{corollaryv2}.(ii). 
Suppose next to the contrary that $\mathcal K_{n} \in \mathcal{SI}_{n}(\mathcal L(Z))$. Hence, by Lemma \ref{newlemma}, we have
\[J_n  \begin{bmatrix}
0&0\\
S_n^n&0
\end{bmatrix} P_n  =
J_n  \left(\begin{bmatrix}
0&0\\
I_{X_{n}}&0
\end{bmatrix} T_n^n \right) P_n 
 = \left(J_n  \begin{bmatrix}
0&0\\
I_{X_{n}}&0
\end{bmatrix} P_n\right)R^n_n 
\in   \mathcal  K_{n} .\]
Above  we have applied the identities  $P_n J_n = I_{Z_{n}}$ and $R^{n}_n = J_nT^{n}_nP_n$.
Observe next that if 
\[
U = \sum_{k=1}^n a_k R_n^k + V \in \mathcal  K_{n} = span(R_n,\ldots, R_n^n) + \overline{\mathcal{QN}_{p_n}(Z)^{n+1}}
\]
for some scalars $a_1,\ldots , a_n$ and $V \in \overline{\mathcal{QN}_{p_n}(Z)^{n+1}}$, then
\[
P_nUJ_n =  \sum_{k=1}^n a_k P_n R_n^kJ_n + P_nVJ_n =   \sum_{k=1}^n a_k T_n^k + P_nVJ_n \in   \mathcal M_{n},
\]
where  $\mathcal M_{n} \subset \mathcal L(Z_n)$ is the closed $(n+1)$-subideal  defined in  \eqref{lastideal2}. In particular, this yields that 
$\begin{bmatrix}
0&0\\
S_n^n&0
\end{bmatrix}\in \mathcal M_{n}$, which was already shown to be impossible during the proof of Theorem \ref{general} 
(see the verification of \eqref{1409} and recall from the proof of part (i) that $S_n^n\notin \overline{\mathcal{QN}_{p_n}(X_n)^{n+1}}$). 
\end{proof}

\begin{remark}
 Theorem \ref{general} can also be applied to obtain a variant of Theorem \ref{nsubid}.(i) for specific closed subspaces of $\ell^p$ failing the A.P. for $p>6$. In fact, let $n\in\mathbb N$ be fixed and $p\in(2(n+2),2(n+3)]$. According to the proof of \cite[Theorem 5.3]{W23}, there is a closed subspace $Z\subset\ell^p$ and an operator $S\in\mathcal{QN}_p(Z)$ such that  $S^n\notin\overline{\mathcal{QN}_p(Z)^{n+1}}$, see \cite[(5.9) and (5.10)]{W23}. In particular, condition \eqref{crit} is satisfied for the closed ideal $\mathcal I=\overline{\mathcal{QN}_p(Z)}$, and thus $\mathcal{SI}_{n}(\mathcal L(Z\oplus Z))\subsetneq\mathcal{SI}_{n+1}(\mathcal L(Z\oplus Z))$ by Theorem \ref{general}.
 \end{remark}
  
The Banach operator ideal  component $\mathcal B := (\mathcal{QN}_p(X),\vert \cdot \vert_p)$ is also a Banach algebra in its own right, where 
$\vert \cdot \vert_p$ is the associated complete ideal norm. 
We include a variant of Theorem \ref{nsubid}.(i)  for $\mathcal B$, where  the subalgebras and $n$-subideals 
are closed in the  $\vert \cdot \vert_p$-norm. This setting is outside the frame of Theorem \ref{general}, but Lemma  \ref{nsubpropv1} and Corollary \ref{corollaryv2} are available.
 
 \begin{proposition}\label{nsubidqn}
  For any $n \ge 2$ and $p \in (2n,2(n+1)]$ there is a closed subspace $Z_n \subset c_0$ and a closed subalgebra  
  $\mathcal J_n \subset \mathcal B := (\mathcal{QN}_p(Z_n),\vert \cdot \vert_p)$ such that 
  \[
   \mathcal J_n \in \mathcal{SI}_{n}(\mathcal B) \setminus \mathcal{SI}_{n-1}(\mathcal B).
 \]
 \end{proposition}
 
 \begin{proof}
 We sketch the main differences to Theorems  \ref{general} and \ref{nsubid}.  
 
 Fix $n \ge 2$ and $p \in (2n,2(n+1)]$. As  in the proof of Theorem  \ref{nsubid}  we pick a closed linear subspace $X_n \subset c_0$ and 
an operator  $S \in \mathcal{QN}_p(X_n)$ such that  $S^n \notin \mathcal A(X_n)$. 
Let $Z_n=X_n\oplus X_n$ and consider 
$T=
 \begin{bmatrix}
 S&0\\
0&0
\end{bmatrix}\in\mathcal{QN}_p(Z_n)$. For $1 \le k \le n$ we define
\[
\mathcal J_k  :=span(T,\ldots,T^k)+\overline{\mathcal B^{k+1}}^{\vert \cdot \vert_p}.
\]
The proof of Corollary \ref{corollaryv2}  implies that
\begin{equation}\label{chainqnp}
\mathcal J_n \subset \mathcal J_{n-1} \subset \cdots \subset  \mathcal J_1 \subset \mathcal B = \mathcal{QN}_p(Z_n)
\end{equation}
is a chain of $\vert \cdot \vert_p$-closed relative ideals. In fact,  if $\mathcal L_k=span(T,\ldots,T^k)+\mathcal B^{k+1}$ for $1\le k\le n$, 
then Corollary \ref{corollaryv2}.(i) yields that 
$\mathcal L_n\subset\cdots\subset\mathcal L_1\subset \mathcal B$ 
is a chain of relative ideals. 
Moreover, each subalgebra $\mathcal J_k$ is $\vert\cdot\vert_p$-closed in $\mathcal B$ as a finite-dimensional extension of $\overline{\mathcal B^{k+1}}^{\vert \cdot \vert_p}$, and thus 
$\mathcal J_k=\overline{\mathcal L_k}^{\vert \cdot \vert_p}\subset \mathcal B$ for $1\le k\le n$ (cf. 
the proof of Corollary \ref{corollaryv2}.(ii)).
The claim in \eqref{chainqnp} follows from the continuity of the product in the Banach algebra $\mathcal B$, and hence $\mathcal J_n\in\mathcal{SI}_n(\mathcal B)$. 
\smallskip

Next, suppose to the contrary that $\mathcal J_n\in\mathcal{SI}_{n-1}(\mathcal B)$.
By Lemma \ref{newlemma} we have 
 \begin{equation}\label{iterate}
\begin{bmatrix}
0&0\\
S^n&0
\end{bmatrix} = 
\begin{bmatrix}
0&0\\
S&0
\end{bmatrix} \circ  T^{n-1} \in  \mathcal J_n,
\end{equation}
since $\begin{bmatrix}
0&0\\
S&0
\end{bmatrix} \in\mathcal B$.  
We may thus write 
\[
\begin{bmatrix}
0&0\\
S^n&0
\end{bmatrix} = \sum_{k=1}^n a_kT^k + U = \begin{bmatrix}
\sum_{k=1}^n a_kS^k+U_{11}&U_{12}\\
U_{21}&U_{22}
\end{bmatrix},
\]
where  $U = \begin{bmatrix}
U_{11}&U_{12}\\
U_{21}&U_{22}
\end{bmatrix} \in  \overline{\mathcal B^{n+1}}^{\vert \cdot \vert_p}$. We observe next that  
\begin{equation}\label{qnp1}
\overline{\mathcal B^{n+1}}^{\vert \cdot \vert_p} \subset  \mathcal A(Z_n).
\end{equation}
In fact, from \eqref{hol}, \eqref{mono} and \eqref{qnapp} we obtain that
\[
\mathcal B^{n+1} = \mathcal{QN}_p(Z_n)^{n+1} \subset   \mathcal{QN}_{p/(n+1)}(Z_n)  \subset \mathcal{QN}_2(Z_n)  \subset \mathcal A(Z_n)
\]
since $(n+1)/p \le 1$ and $p/(n+1) \le 2$.  This implies  \eqref{qnp1}, since
the operator norm satisfies $\Vert \cdot \Vert \le \vert \cdot \vert_p$ by \eqref{mono}.

By combining these facts we reach  the contradiction that $S^n \in \mathcal A(X_n)$. Thus $\mathcal J_{n} \notin \mathcal{SI}_{n-1}(\mathcal B)$. 
 \end{proof}
 
 \smallskip

Theorem \ref{general} also applies to a class of  $p$-compact operators, which is related to $\mathcal{QN}_p$ by duality.
Let $X$ and $Y$ be Banach spaces, and $1 < p < \infty$. We say that  $T \in \mathcal L(X,Y)$ is a \textit{(Sinha-Karn) $p$-compact} operator, 
denoted $T \in \mathcal{SK}_p(X,Y)$, if there is a strongly $p$-summable sequence $(y_k)$ in $Y$ such that 
\[
T(B_X) \subset \Big\{\sum_{k=1}^\infty a_ky_k: (a_k) \in B_{\ell^{p'}}\Big\}.
\] 
Here  $1/p + 1/p' = 1$ and $B_Z$ is the closed unit ball of the space $Z$. 
There is a complete norm $\vert \cdot \vert_{ \mathcal{SK}_p}$ such that  $( \mathcal{SK}_p, \vert \cdot \vert_{ \mathcal{SK}_p})$ 
defines a Banach operator ideal, see e.g. \cite[Theorem 4.2]{SK02}. 
(The classes $\mathcal{SK}_p$ were introduced in \cite{SK02} as the $p$-compact operators, but we use the above terminology to distinguish them from 
an earlier  notion of  $p$-compactness in the literature, see e.g. \cite[p. 529]{Pi14}.)
Properties of $\mathcal{SK}_p$ have been studied quite intensively, see e.g.  \cite{O12}, \cite{GLT12},  
\cite[Section 3]{W23} and their  references. 
By \cite[Theorem 2.8]{GLT12} one has 

$\bullet$  $T \in \mathcal{SK}_p(X,Y)$ if and only if $T^* \in \mathcal{QN}_p(Y^*,X^*)$, 

$\bullet$  $T \in \mathcal{QN}_p(X,Y)$ if and only if $T^* \in \mathcal{SK}_p(Y^*,X^*)$,

\noindent where the respective ideal norms are preserved. Hence 
the classes $\mathcal{SK}_p$  satisfy the exact analogues of \eqref{mono}, \eqref{hol} and \eqref{qnapp}.

We formulate a variant for $\mathcal{SK}_p$ of part (i) of Theorem \ref{nsubid}, which does not directly follow by 
duality from the analogous result for $\mathcal{QN}_p$ (because the  spaces $Z_n$ below are non-reflexive).

 \begin{example}\label{nsubidsk} 
  Let $n \in \mathbb N$ and $p \in (2n, 2(n+1)]$. 
 Then there is a closed subspace $Z_n \subset c_0$ and a closed subalgebra  $\mathcal M_{n}$ of $\overline{\mathcal{SK}_p(Z_n)}$ such that 
  \[
  \mathcal M_{n} \in \mathcal{SI}_{n+1}(\mathcal L(Z_n)) \setminus \mathcal{SI}_{n}(\mathcal L(Z_n)).
  \] 
 \end{example}
 
 \begin{proof}
 The argument  follows the general outline  of  Theorem \ref{nsubid}.(i).
 According to \cite[Proposition 4.3]{W23} there is a closed subspace $Y_n\subset c_0$ as well as 
$V \in\mathcal{SK}_p(Y_n)$ such that $V^n\notin \mathcal A(Y_n)$. 

We will also require the fact that  if $2n <  p \le 2(n+1)$, then
\begin{equation}\label{powers2} 
\overline{\mathcal{SK}_p(Y)^{n+1}} = \mathcal A(Y)
\end{equation}
holds for any Banach space $Y$.
This equality is verified exactly as in the proof of  \eqref{powers1} by using the $\mathcal{SK}_p$-versions of properties \eqref{mono} - \eqref{qnapp}
(cf.  \cite[Remarks 4.2.(ii)]{W23}).

Let $Z_n = Y_n \oplus Y_n$. The result follows by applying Theorem \ref{general} for the closed ideal $\mathcal I = \overline{\mathcal{SK}_p(Y_n)}$
of $\mathcal L(Y_n)$.  Here the closed $(n+1)$-subideal is
\begin{equation*}
\mathcal M_{n}= span(T,\ldots,T^{n})+ \overline{\mathcal{SK}_p(Z_n)^{n+1}},
\end{equation*}
where $T=
 \begin{bmatrix}
V&0\\
0&0
\end{bmatrix}\in \mathcal{SK}_p(Z_n)$.
 \end{proof} 
 %%%
 
 \section{Infinite chains of algebraic $n$-subideals of $\mathcal L(X)$}\label{algebraic}
 
 %%%
 
Let $X$ be a Banach space and $n \in \mathbb N$. We recall the notation  $\mathcal{ASI}_n(\mathcal L(X))$
from \eqref{asin} for the class of algebraic $n$-subideals of $\mathcal L(X)$ defined by \eqref{3103}. Earlier
Fong and Radjavi \cite{FR83} obtained explicit non-trivial  algebraic 2-subideals 
$\mathcal J \in \mathcal{ASI}_2(\mathcal L(\ell^2))$ (see Remarks \ref{ansub}.(2) below for details). 
Their results were generalized by Patnaik and Weiss \cite{PW13}, \cite{PW12}, \cite{PW14}.

The main result of this section highlights striking differences between the properties of the classes $\mathcal{ASI}_n(\mathcal L(X))$ and those of 
 $\mathcal{SI}_n(\mathcal L(X))$  studied in Section \ref{nsubs},  for a large family of classical spaces $X$ which includes  $\ell^2$.
 Recall  that for $X = \ell^p$ with $1 \le p < \infty$ and $X = c_0$ one has 
 \[
 \mathcal{SI}_n(\mathcal L(X)) = \mathcal{SI}_1(\mathcal L(X))
 \]
 for any $n \ge 2$ by Example \ref{coll}.(1).
 By contrast, Theorem \ref{asi3}  below demonstrates  that if
 $X$ is a Banach space with an unconditional basis and $X \oplus X \approx X$, then $\mathcal K(X)$ 
 contains a family the size of the continuum, which consists of countable decreasing chains $(\mathcal I_n)$  for which 
 \[
 \mathcal I_n \in \mathcal{ASI}_{n+1}(\mathcal L(X)) \setminus \mathcal{ASI}_n(\mathcal L(X)), \quad n \in \mathbb N.
 \]
The construction shares some common features with those of Theorems \ref{general} and \ref{nsubid}, but  a crucial role will be played by 
the operator ideals $\mathcal L^{(e)}_r$ consisting of the operators having $r$-summable sequences of entropy numbers
for $0 < r < \infty$. We first recall the concepts and results required here. 

\smallskip

Let $X$ and $Y$ be Banach spaces.  The $n$:th (dyadic) entropy number of $S \in \mathcal L(X, Y)$ is 
\[
e_n(S) = \inf \{\varepsilon > 0: SB_X \subset \{y_1,\ldots , y_q\} + \varepsilon B_Y, q \le 2^{n-1}\}, \quad  n \in \mathbb N.
\]
For $0 < r < \infty$ define 
\[
\mathcal L^{(e)}_r(X, Y) = \{T \in \mathcal L(X, Y):   \big(e_n(T)\big) \in \ell^r\}.
\]
It is known that $(\mathcal L^{(e)}_r, \vert \cdot \vert_r)$ defines a quasi-normed Banach operator ideal in the sense of Pietsch,
see e.g.  \cite[Section 1.6]{CS90} or \cite[Section 14.3]{Pi80},  where 
\[
\vert T\vert_r := \Big(\sum_{n=1}^\infty e_n(T)^r\Big)^{1/r}, \quad T \in \mathcal L^{(e)}_r(X, Y),
\]
is the associated complete quasi-norm $\vert \cdot \vert_r$.
It follows that  the components $\mathcal L^{(e)}_r(X)$ are  algebraic ideals of $\mathcal L(X)$ for any space $X$ and $0 < r < \infty$. Recall that $\mathcal L^{(e)}_r(X) \subset \mathcal K(X)$ for any $X$, see e.g.  \cite[p. 40]{CS90}.
Moreover,  $\mathcal L^{(e)}_r(\ell^2) = \mathcal S_r$ for $r \in (0, \infty)$,
where $\mathcal S_r$ is the corresponding Schatten ideal of $\mathcal L(\ell^2)$, see \cite[15.5.10]{Pi80}.

We will require the following H{\"o}lder property of the entropy  ideals $\mathcal L^{(e)}_r$: 
\begin{equation}\label{hold3}
\textrm{ if } S \in \mathcal L^{(e)}_q(Y, Z) \textrm{ and } T \in \mathcal L^{(e)}_s(X, Y), \textrm{ then }  ST \in \mathcal L^{(e)}_r(X, Z),
\end{equation} 
for Banach spaces $X, Y$ and  $Z$, where $0 < r < \infty$ and $\frac{1}{r} = \frac{1}{q} + \frac{1}{s}$, see e.g. \cite[Proposition 1.d.19]{K86}.
 In addition,
\begin{equation}\label{mul4}
e_n(ASB) \le \Vert A\Vert \cdot \Vert B\Vert \cdot e_n(S), \quad n \in \mathbb N,
\end{equation}
 for compatible operators $A, S$ and $B$, see e.g. \cite[p. 21]{CS90}.
 
 Let $X$ be a Banach space with a normalized unconditional Schauder basis $(x_k)$. Any bounded sequence $t = (t_k)$ defines 
 the bounded diagonal operator $D_t \in \mathcal L(X)$ by 
\begin{equation}\label{diagop2}
D_t(x_k) = t_kx_k, \quad k \in \mathbb N, 
\end{equation}
cf. \cite[Proposition 1.c.7]{LT77}. The following result established by Gordon, K{\"o}nig and Sch{\"u}tt \cite{GKS86} will be a central ingredient of the argument:  if $0 < r < \infty$, 
then for any sequence $t=(t_k)$ such that $t_1\ge t_2\ge\cdots>0$ one has 
\begin{equation}\label{diag5}
D_t \in \mathcal L^{(e)}_r(X) \textrm{ if and only if } t = (t_k) \in \ell^r.
\end{equation}
In fact, if $(x_k)$ is a $1$-unconditional basis of the real Banach space $X$, then \eqref{diag5}
is contained in \cite[Proposition 1.7 and Corollary 1.8]{GKS86}. 
If $(x_k)$ is a $1$-unconditional basis of the complex space $X$, 
then we refer to  the Remark following \cite[Corollary 1.8]{GKS86} (see also \cite[Proposition 1.5.1]{CS90} and \cite[Corollary 2.d.3]{K86} for further details).
The case of an arbitrary (normalized) unconditional bases $(x_k)$  is deduced from
the standard fact, see e.g. \cite[pp. 17-18]{LT77},  that there is an equivalent norm $\vert \cdot \vert$ on $X$ such that $(x_k)$ 
is $1$-unconditional in $(X, \vert \cdot \vert)$. In fact, let $J:X\to (X,|\cdot|)$ be the isomorphic identity operator 
and define \[\theta:\mathcal L(X) \to \mathcal L\big((X, \vert \cdot \vert)\big),\quad U\mapsto JUJ^{-1}.\] 
It follows that $\theta$ is a Banach algebra isomorphism such that $\theta(\mathcal L^{(e)}_r(X)) = \mathcal L^{(e)}_r\big((X, \vert \cdot \vert)\big)$. 
In particular, this yields \eqref{diag5} in full generality for both real and complex scalars.  
\medskip

The entropy ideals $\mathcal L^{(e)}_r$ were originally introduced in order to measure the degree of compactness of operators,  
and the following application is unexpected.

\begin{theorem}\label{asi3}
Let $X$ be a (real or complex) Banach space which has a normalized unconditional Schauder basis $(x_k)$.
Then there is a family \[\mathfrak F = \{\big(\mathcal K_n^{(p)}\big)_{n\in \mathbb N} : p \in (1,\infty)\}\] of chains of algebraic $n$-subideals of 
$\mathcal L(X\oplus X)$ such that the following properties hold: 

\begin{itemize}
\item[(i)]  
For each $p \in (1,\infty)$ the sequence  
\begin{equation}\label{nchain} 
\cdots\subset \mathcal K^{(p)}_n\subset\cdots\subset \mathcal K_2^{(p)}\subset \mathcal K^{(p)}_1 = \mathcal L^{(e)}_p(X \oplus X) \subset \mathcal L(X\oplus X)
\end{equation}
is a strictly decreasing chain  of relative algebraic ideals.

\item[(ii)]   
For each $n \ge 2$ and any $1 < p < \infty$ the algebraic $n$-subideals  
\[
\mathcal K^{(p)}_n \in \mathcal{ASI}_n(\mathcal L(X\oplus X)) \setminus \mathcal{ASI}_{n-1}(\mathcal L(X\oplus X)).
\]

\item[(iii)] 
For any  $1 < p < q < \infty$ the chains $(\mathcal K^{(p)}_n)$ and $(\mathcal K^{(q)}_n)$ are eventually incomparable.
\end{itemize}

If  $X \oplus X \approx X$, then there is an algebra isomorphic  version of the family $\mathfrak F$ in  $\mathcal L(X)$.
\end{theorem}

\begin{proof}
For  $1<p<\infty$, let $t_p=(t_p(k))$, where
\begin{equation}\label{pseq}
t_p(k)=\frac{1}{(k+1)^{1/p}(\log(k+1))^p}, \quad k \in \mathbb N.
\end{equation}
Observe that the sequence 
\begin{equation}\label{ellp}
t_p\in\ell^p\setminus\bigcup_{1\le q<p}\ell^q,
\end{equation}
since the series 
 $\sum_{k=2}^\infty \frac{1}{k^a(\log(k))^b}$
converges for $a=1$ and $b>1$,  and diverges for $a<1$, see e.g. \cite[Theorem 3.29]{R64}.
Moreover, the sequences $t_p$ are decreasing, since 
the map $x \mapsto (x+1)^{1/p}(\log(x+1))^p>0$ is strictly increasing on $[1,\infty)$.

Let $\mathcal I_p:=\mathcal L_p^{(e)}(X)$ and  $\mathcal J_p:=\mathcal L_p^{(e)}(X\oplus X)$.
Since $\mathcal L_p^{(e)}$ is an operator ideal it follows that
\begin{equation}\label{Jp}
\mathcal J_p =\begin{bmatrix}
\mathcal I_p&\mathcal I_p\\\mathcal I_p&\mathcal I_p
\end{bmatrix}
\end{equation}
is an algebraic ideal of $\mathcal L(X\oplus X)$. 
For the sequence $t_p$ from  \eqref{pseq}, let  $D_{t_p} \in \mathcal L(X)$ be the corresponding diagonal operator 
as in \eqref{diagop2} with respect to the unconditional basis $(x_k)$ of $X$.
We define  
\[
U_p=\begin{bmatrix}
D_{t_p}&0\\0&0
\end{bmatrix}\in \mathcal L(X\oplus X). 
\]
Observe that  $U_p \in \mathcal J_p$, since $D_{t_p} \in \mathcal I_p$  in view of \eqref{diag5}, as $t_p \in \ell^p$ is positive and decreasing.

Let
\[
\mathcal K^{(p)}_n = span\{U_p^k : 1\le k<n\}+\mathcal J_p^n
\]
for $n \ge 2$ and put $\mathcal K^{(p)}_1 =\mathcal J_p$. It follows from Corollary \ref{corollaryv2}.(i) that 
\[
\cdots\subset \mathcal K^{(p)}_n \subset\cdots\subset \mathcal K^{(p)}_2\subset \mathcal K^{(p)}_1 =\mathcal J_p\subset \mathcal L(X\oplus X)
\]
is a chain of relative ideals, so that $\mathcal K^{(p)}_n \in  \mathcal{ASI}_{n}(\mathcal L(X\oplus X))$ for $n \in \mathbb N$.

\smallskip

Towards (ii) we next  claim that  
\begin{equation}\label{150526}
\mathcal K^{(p)}_n \notin  \mathcal{ASI}_{n-1}(\mathcal L(X\oplus X))\end{equation}  
for any $n \ge 2$. This will also imply  that 
$\mathcal K^{(p)}_n \varsubsetneq \mathcal K^{(p)}_{n-1}$ for $n \ge 2$. 
In fact, we will show the stronger result that 
\begin{equation}\label{150526_2}
\mathcal K^{(p)}_n \notin  \mathcal{ASI}_{n-1}(\mathcal K(X\oplus X)),\end{equation} 
which will be relevant for  Remark \ref{ansub}.(2) below. The fact in \eqref{150526_2} yields \eqref{150526}, because if there exists a chain
\[\mathcal K^{(p)}_{n}=\mathcal R_{n-1}\subset\mathcal R_{n-2}\subset\cdots\subset\mathcal R_1\subset\mathcal L(X\oplus X)\] of relative ideals, 
then it is straightforward to check that
\[\mathcal K^{(p)}_{n}=\widehat{\mathcal R}_{n-1}\subset \widehat{\mathcal R}_{n-2}\subset\cdots \subset \widehat{\mathcal R}_1\subset\mathcal K(X\oplus X)\] 
is also a chain of relative ideals, where $\widehat{\mathcal R}_k=\mathcal R_k\cap\mathcal K(X\oplus X)$ for $k=1,\ldots,n-1$.

For \eqref{150526_2} we assume to the contrary that  $\mathcal K^{(p)}_n \in  \mathcal{ASI}_{n-1}(\mathcal K(X\oplus X))$ for some $n\ge 2$. Let $s=(s(k))$, where   \[s(k)=1/\log(k+1),\quad k\in\mathbb N.\] Since $s\in c_0$, the diagonal operator $D_s:X\to X$ 
with respect to the unconditional basis $(x_k)$ is compact. In fact, if $P_r \in \mathcal L(X)$ is the basis projection of $X$ onto $span\{x_k: 1 \le k \le r\}$, then 
\cite[Proposition 1.c.7]{LT77} yields  that
\[
\Vert D_s - P_rD_s\Vert \le 2K \sup_{j\ge r+1} \vert s_j\vert \to 0 , \quad r \to \infty.
\]
Here $K$ is the unconditional basis constant of $(x_k)$.

In particular, $\begin{bmatrix}0&0\\D_s&0\end{bmatrix}\in\mathcal K(X\oplus X)$. Lemma \ref{newlemma} yields that
\[
\begin{bmatrix}
0&0\\D_s (D_{t_p}^{n-1})&0
\end{bmatrix}= 
\begin{bmatrix}
0&0\\
D_s&0
\end{bmatrix}  \Big(\begin{bmatrix}
D_{t_p}&0\\0&0
\end{bmatrix}\Big)^{n-1} =
\begin{bmatrix}
0&0\\D_s&0
\end{bmatrix}
U_p^{n-1}\in \mathcal K_n^{(p)}.
\]
Hence there are scalars $a_1,\ldots, a_{n-1}$ 
and  $R = \begin{bmatrix}
R_{11}&R_{12}\\
R_{21}&R_{22}
\end{bmatrix} \in  \mathcal J_p^{n}$ such that  
\[
\begin{bmatrix}
0&0\\
D_s (D_{t_p}^{n-1})&0
\end{bmatrix} = \sum_{k=1}^{n-1} a_kU_p^k + R = \begin{bmatrix}
\sum_{k=1}^{n-1} a_kD_{t_p}^k+R_{11}&R_{12}\\
R_{21}&R_{22}
\end{bmatrix}.
\]
From \eqref{Jp} we get by induction that
\[
\mathcal J_p^{n}=\begin{bmatrix}
\mathcal I_p^n&\mathcal I_p^n\\  
\mathcal I_p^n&\mathcal I_p^n
\end{bmatrix}.
\]
Hence, from the H{\"o}lder property \eqref{hold3} of the entropy ideals $\mathcal L_r^{(e)}$ we obtain that  
\[
D_{s\cdot{(t_p)}^{n-1}} = D_s (D_{t_p}^{n-1}) \in \mathcal I_p^n=\mathcal L_{p}^{(e)}(X)^n\subset \mathcal L_{p/n}^{(e)}(X),
\]
where $s\cdot (t_p)^{n-1}$ is a positive decreasing sequence. 
Finally, \eqref{diag5} yields that $s\cdot(t_{p})^{n-1}\in\ell^{p/n}$, so that 
\[
\sum_{k=1}^\infty \left(s(k)t_p(k)^{n-1}\right)^{p/n}=\sum_{k=1}^\infty \frac{1}{(k+1)^{1-\frac{1}{n}}(\log(k+1))^{b}} <\infty,
\]
where $b = \frac{p(p(n-1)+1)}{n}$. This contradicts the fact stated after \eqref{ellp}. Hence we have  completed the proof of parts (i) and (ii).
\medskip

\textit{Proof of part (iii)}. Let $1 < p < q < \infty$ be arbitrary. We claim  that the chains
$\big(\mathcal K^{(p)}_n\big)$ and $\big(\mathcal K^{(q)}_m\big)$  are not comparable for all large enough $n$ and $m$.

Suppose first that $m \in \mathbb N$ is arbitrary. Note that $U_{q}\in \mathcal K_m^{(q)}\setminus \mathcal K_1^{(p)}$
since  the $(1,1)$-component $D_{t_q}\notin \mathcal I_p$.  Consequently 
\begin{equation}\label{KmnotKnp}
\mathcal K_m^{(q)}\not\subset \mathcal K_n^{(p)} \textrm{ for all } m, n \in\mathbb N, 
\end{equation}
as $\mathcal K_n^{(p)} \subset \mathcal K_1^{(p)}$ for $n \ge 2$ by  part (i).

In the other direction,  for $1<p<q<\infty$ there is $m = m(p,q) \in\mathbb N$ with $m\ge 2$, such that 
\begin{equation}\label{choice}
\frac{q}{m}<p\le \frac{q}{m-1}.
\end{equation}
We claim that 
\begin{equation}\label{converse}
\mathcal K_n^{(p)}\not\subset\mathcal K_r^{(q)}
\end{equation}
holds  for any $n\in\mathbb N$ and $r\ge m$. 
Since $U_p\in \mathcal K_n^{(p)}$ and $\mathcal K_r^{(q)}\subset \mathcal K_m^{(q)}$ for any $r \ge m$, it will be enough 
to verify that $U_p\notin \mathcal K_m^{(q)}$. 

Assume towards a contradiction that $U_p\in \mathcal K_m^{(q)}$, so that $U_p-\sum_{k=1}^{m-1}a_k U_q^k\in \mathcal J_q^m$ for suitable 
scalars $a_1, \ldots, a_{m-1}$. It follows  that 
\begin{equation}\label{5326}
D_{t_p}-\sum_{k=1}^{m-1}a_k (D_{t_q})^k\in \mathcal I_q^m=\mathcal L_{q}^{(e)}(X)^m\subset \mathcal L_{q/m}^{(e)}(X),
\end{equation}
by considering the (1,1)-component and using the H\"older property \eqref{hold3}.  Put 
\[
S=\{k\in\{1,\ldots,m-1\} : a_k\neq 0\}.
\]
We have the following possibilities. 
\medskip

(1)\  $S=\emptyset$; (2)\  $|S|\ge 2$; (3)\  $S=\{k\}$, where $1\le k<m-1$; (4)\  $S=\{m-1\}$.

\medskip

We will verify that each of these alternatives lead to a contradiction. The monotonicity property $\mathcal L_{r}^{(e)}(X)\subset\mathcal L_{s}^{(e)}(X)$ for $r<s$ will repeatedly be used.

(1) If $S=\emptyset$, then we obtain $D_{t_p}\in \mathcal L_{q/m}^{(e)}(X)$ from $\eqref{5326}$ and thus $t_p\in\ell^{q/m}$. This  is a contradiction since $q/m<p$
by \eqref{choice}.

\smallskip

(2) If $|S|\ge 2$, let $r=\min S$. Then $r+1\le m-1$ and \eqref{5326} implies that 
\[
D_{t_p}-\sum_{k\in S\setminus\{r\}}a_kD_{t_q^k}-a_rD_{t_q^r}\in \mathcal L_{q/m}^{(e)}(X)\subset \mathcal L_{q/(m-1)}^{(e)}(X)\subset \mathcal L_{q/(r+1)}^{(e)}(X).
\]
Since $t_p\in\ell^p\subset\ell^{q/(m-1)}\subset\ell^{q/(r+1)}$, we get $D_{t_p}\in\mathcal L_{q/(r+1)}^{(e)}(X)$ 
from \eqref{diag5}. Moreover, for all $k\in S$ with $k>r$ we have $t_q^k\in\ell^{q/k}\subset\ell^{q/(r+1)}$, and thus $D_{t_q^k}\in\mathcal L_{q/(r+1)}^{(e)}(X)$
as above. 
Deduce that $a_rD_{t_q^r}\in\mathcal L_{q/(r+1)}^{(e)}(X)$, so that $t_q^r\in\ell^{q/(r+1)}$ once again in view of \eqref{diag5} as $a_r\neq 0$. 
It follows that  $t_q\in\ell^{qr/(r+1)}$, which is a contradiction since $qr/(r+1)<q$.

\smallskip 

(3) If $S=\{k\}$ for some $1\le k< m-1$, then 
\[
D_{t_p}-a_kD_{t_q^k}\in\mathcal L_{q/m}^{(e)}(X)\subset \mathcal L_{p}^{(e)}(X)
\] 
by \eqref{5326}, so that $D_{t_q^k}\in \mathcal L_{p}^{(e)}(X)$ as $a_k\neq 0$. According to  \eqref{diag5} this means that $t_q\in\ell^{kp}$, 
which is a contradiction since $kp< (m-1)p\le q$ by \eqref{choice}. 

\smallskip

(4) If $S=\{m-1\}$, then  
\begin{equation}\label{5326_2}
D_{t_p}-aD_{t_q^{m-1}}=D_{t_p-at_q^{m-1}}\in\mathcal L_{q/m}^{(e)}(X)
\end{equation}
for some $a=a_{m-1}\neq 0$ by \eqref{5326}. If $(m-1)p<q$ we obtain by arguing as in (3) that $t_q^{m-1}\in\ell^p$. Thus $t_q\in \ell^{(m-1)p}$ which contradicts \eqref{ellp}. 

\smallskip

There remains to analyze the final subcase  $(m-1)p=q$ from alternative (4). Towards this, let $a\neq 0$ in  \eqref{5326_2}, and write
\[
u:=t_p-at_q^{m-1}. 
\]
By the definition of $t_p$ in \eqref{pseq} we have
\[
\frac{u(k)}{t_p(k)}=1-\frac{at_q(k)^{m-1}}{t_p(k)}=1-\frac{a}{(\log(k+1))^{(m-1)^2p-p}}\to 1
\]
as $k\to\infty$. Note that $m \ge 3$ as $(m-1)p=q$ and $p < q$. 
Consequently, there is $k_0\in\mathbb N$ such that $u(k)\neq 0$ and $|t_p(k)/u(k)|\le 2$ for all $k\ge k_0$. Define the bounded sequence $b=(b(k))$, where
\[b(k)=\begin{cases}
0,&k<k_0\\
t_p(k)/u(k),&k\ge k_0.
\end{cases}\]
Since the basis $(x_k)$ is unconditional, the corresponding diagonal operator $D_b:X\to X$ is bounded. 
Let $P_0 \in \mathcal L(X)$ be the projection onto the linear span of the first $k_0-1$ basis vectors. Clearly
\[D_bD_u=(I_X-P_0)D_{t_p}=D_{t_p}-F\] 
where $F=P_0D_{t_p}\in\mathcal F(X)$ and $D_u=D_{t_p-at_q^{m-1}}\in\mathcal L_{q/m}^{(e)}(X)$ by \eqref{5326_2}. Since $\mathcal L_{q/m}^{(e)}$ is an operator ideal, it follows that 
\[D_{t_p}=D_bD_u+F\in\mathcal L_{q/m}^{(e)}(X).\]
Since $t_p$ is positive and decreasing, we get that $t_p\in\ell^{q/m}$ in view of \eqref{diag5}. But this contradicts \eqref{ellp}, as $q/m<q/(m-1)=p$. 

Hence all the cases (1)--(4) lead to a contradiction. We conclude  that $U_p\notin \mathcal K_m^{(q)}$. Altogether we have verified \eqref{KmnotKnp} and \eqref{converse}, which completes the proof of part (iii).

\smallskip

Finally, suppose that $X\oplus X \approx X$, and let $V: X\to  X\oplus X$ be a linear isomorphism.  Recall that the map
$S \mapsto \theta(S) = V^{-1}SV, \ S \in \mathcal L(X \oplus X)$, defines a Banach algebra isomorphism $\mathcal L(X \oplus X)\to \mathcal L(X)$. 
Lemma \ref{BAiso1} implies that $\theta$ maps countable decreasing chains of relative algebraic ideals 
in $\mathcal L(X \oplus X)$ to corresponding chains in $\mathcal L(X)$. In particular, the family of chains 
$\big(\theta(\mathcal K^{(p)}_n)\big)_{n\in\mathbb N}$ of  $\mathcal L(X)$ for $1 < p< \infty$  will also satisfy the properties  (i), (ii) and (iii) stated in Theorem \ref{asi3}.
\end{proof} 

\begin{remarks}\label{ansub}
(1) Let $X = \ell^2$.  We verified in \eqref{150526_2}
for $n=2$ and $1 < p < \infty$  that the non-trivial algebraic $2$-subideals $\mathcal K_2^{(p)}$ of $\mathcal L(\ell^2\oplus \ell^2)$
fail to be ideals of  $\mathcal K(\ell^2\oplus \ell^2)$.  This implies that $\mathcal K_2^{(p)}$ differ from the earlier constructions of algebraic 2-subideals 
due to Fong and Radjavi \cite{FR83}, which are ideals of $\mathcal K(\ell^2)$.

Namely, let  $\mathcal J$ be an algebraic ideal of  $\mathcal K(\ell^2)$, and denote by
$[\mathcal S]_{\mathcal J}$ the ideal of $\mathcal J$  generated by the subset 
$\mathcal S \subset  \mathcal J$. For instance, \cite[Theorem 1]{FR83} implies that 
\[
[\{D_s\}]_{\mathcal K(\ell^2)} \in \mathcal{ASI}_2(\mathcal L(\ell^2))\setminus\mathcal{ASI}_1(\mathcal L(\ell^2)),
\]
 where $D_s \in \mathcal K(\ell^2)$ is the diagonal operator with
$s = (1/n^{\alpha})$ for $\alpha > 0$. Subsequently  Patnaik and Weiss \cite{PW13}, \cite{PW12}, \cite{PW14} characterized the algebraic $2$-subideals  $[\mathcal S]_{\mathcal J}$ which 
are ideals of $\mathcal L(\ell^2)$ for various classes of subsets $\mathcal S \subset  \mathcal J$.  
\smallskip

(2) 
Recall by Proposition \ref{propA} that if $X$ has a Schauder basis, then $\mathcal K(X)$ is the smallest closed (sub)ideal of $\mathcal L(X)$. Thus the entropy ideals employed in the proof of Theorem \ref{asi3} cannot give rise to any non-trivial closed $n$-subideals of $\mathcal L(X)$, since the operator norm closure of $\mathcal L^{(e)}_r(X)$ equals $\mathcal K(X)$
for $0 < r < \infty$.

\smallskip

(3) Figiel \cite{F72} found reflexive Banach spaces $X$ with  an unconditional basis such that $X \oplus X \not\approx X$.
In this case  it is not possible  to transfer subideals from $\mathcal L(X \oplus X)$ to $\mathcal L(X)$ with the help of Lemma \ref{BAiso1}  as at the end of  the proof of  Theorem \ref{asi3}.
\end{remarks}
     
%%%
 
 \section{Concluding remarks}\label{conclude}
 
%%%
 
We include here a few results that extend and clarify some features of  Sections  \ref{nsubs} and \ref{SectionnotAP}.  For instance, 
in  Theorem \ref{general}  there is additional information on certain powers of the closed subideals constructed therein.

Let $\mathcal  A$ be a Banach algebra. 
The ideal of  $\mathcal  A$ generated by the linear subspace $M\subset \mathcal  A$ will be  denoted by $[M]_{\mathcal A}$. 
It is well known that
\begin{equation}\label{generatedideal}
[M]_{\mathcal A}= \mathcal A M+M \mathcal A+ \mathcal A M  \mathcal A+ M,
\end{equation}
where $\mathcal A M=span\{am:  a\in \mathcal A, m\in M\}$, and $M \mathcal A$ as well as  $\mathcal A  M  \mathcal A$ are defined similarly.
We abbreviate our notation as $[M] := [M]_{\mathcal L(X)}$ 
for $\mathcal  A  = \mathcal L(X)$, where $X$ is a Banach space and $M \subset \mathcal L(X)$.

We first discuss powers of closed  $n$-subideals  for Banach algebras $\mathcal  A$. By way of  motivation we recall  a lemma of Andrunakievich  
concerning (ring theoretic) subideals  from ring theory, where the setting need not allow for scalar multiplication.

Let $\mathcal R$ be a ring, and suppose that  $\mathcal J \subset \mathcal I \subset \mathcal R$ are subrings. We say here that 
$\mathcal J$ is a ring $2$-\textit{subideal} of $\mathcal R$ if $\mathcal J$ is a ring  ideal of $\mathcal I$ and  $\mathcal I$ is a ring ideal of $\mathcal R$. 
Such subideals occur in the following  observation  of Andrunakievich (restated in the above terminology):
\textit{if $\mathcal J$ is a ring $2$-subideal of the ring $\mathcal R$, then}
\begin{equation}\label{al}
(\mathcal J)^3_{\mathcal R} \subset \mathcal J,
\end{equation}
see e.g. \cite[Lemma 4]{A58} or \cite[p. 11]{GW04}. 
Above $(\mathcal J)_{\mathcal R}$ is the ring ideal of $\mathcal R$ generated by $\mathcal J$, and the power $(\mathcal J)^3_{\mathcal R}$ 
is the ring ideal of $\mathcal R$ generated by the set 
$\{a_1a_2a_3:  a_j \in (\mathcal J)_{\mathcal R} \textrm{ for } j = 1, 2, 3\}$.

The following result is a version of \eqref{al} for Banach algebras. It is known that 
$\mathcal K(\ell^2)$  contains ring ideals that are not algebra ideals, see  \cite[Example 4.1]{PW14}, so Proposition \ref{andru} concerns  
a different type of ideals compared to \eqref{al}. We include the details for completeness, though the 
argument is quite similar.

\begin{proposition}\label{andru}
If $\mathcal A$  is a Banach algebra and  $\mathcal J\in\mathcal{SI}_{2}(\mathcal A)$, then 
 \[
 \overline{[\mathcal J]_{\mathcal A}^3} \subset \mathcal J.
 \]
\end{proposition}

\begin{proof}
By continuity  of the product it will be enough to verify that $[\mathcal J]_{\mathcal A}^3 \subset \mathcal J$, as 
$\mathcal J$ is a closed subalgebra of $\mathcal A$. Towards this it will suffice by linearity to verify that 
 $s_1s_2s_3\in \mathcal J$ for any $s_1,s_2,s_3\in [\mathcal J]_A$. According to   \eqref{generatedideal} and the linearity of $\mathcal J$ we may assume  that 
$s_2=u_1t_1+t_2u_2+u_3t_3u_4+t_4$,  where $u_i\in  \mathcal   A$ and $t_i\in  \mathcal  J$ for  $i=1,\ldots,4$.
Thus
\begin{equation}\label{1908}
s_1s_2s_3=s_1u_1t_1s_3+s_1t_2u_2s_3+s_1u_3t_3u_4s_3+s_1t_4s_3.
\end{equation}
Here $s_1u_1\in [\mathcal J]_{\mathcal A}$ as $[\mathcal J]_{\mathcal A}$ is an ideal of $ \mathcal A$. By assumption $\mathcal J \subset \mathcal I \subset \mathcal A$,
where $\mathcal I$ is a closed ideal of $\mathcal A$ and $\mathcal J$ is an ideal of $\mathcal I$. Thus $[\mathcal J]_{\mathcal A} \subset \mathcal I$, so that 
$\mathcal  J$ is an ideal of $[\mathcal J]_{\mathcal A}$. This implies that  $t_1s_3\in  \mathcal  J$, and thus  $s_1u_1t_1s_3\in  \mathcal  J$.

In a similar manner one verifies that the other three terms on the right hand side of \eqref{1908} belong to $\mathcal   J$, whence  $s_1s_2s_3\in  \mathcal  J$.
\end{proof}  

The following addition to  Theorem \ref{general}  for  the algebras $\mathcal L(X)$  provides further 
information on certain powers of the closed $(n+1)$-subideals produced therein
(as well as subsequently in Theorems \ref{nsubids2}, \ref{nsubids3} and \ref{nsubid}).

\begin{proposition}\label{general+}
Let $n\in\mathbb N$. Suppose that $X$ is a Banach space for which there is a closed ideal  $\mathcal I\subset \mathcal L(X)$ and an operator $S\in \mathcal I$ 
such that 
\begin{equation}\label{crit+}
S^n\notin \overline{\mathcal I^{n+1}}.
\end{equation} 
Put $Z=X\oplus X$ and let 
\[
\mathcal M_n \in \mathcal{SI}_{n+1}(\mathcal L(Z)) \setminus \mathcal{SI}_{n}(\mathcal L(Z))
\]
be the closed $(n+1)$-subideal defined in \eqref{nsubgen}.  Then  
\begin{itemize}
   \item[(i)]\    $\overline{[\mathcal M_n]^{n+1}}\varsubsetneq \mathcal M_n$. 
    
  \item[(ii)]\   $[\mathcal M_n]^n \not\subset \mathcal M_n$. 
  \end{itemize}
\end{proposition}

\begin{proof}
(i) Recall from \eqref{nsubgen} and  the proof of Theorem \ref{general} that 
\[
\mathcal M_n = span(T, T^2,\ldots,T^n) + \overline{\mathcal J^{n+1}},
\]
where 
\[
 \mathcal J := \begin{bmatrix}
\mathcal I&\mathcal I\\\mathcal I&\mathcal I
\end{bmatrix} \subset \mathcal L(Z)  \textrm{ and }  
T:=\begin{bmatrix}
S&0\\0&0
\end{bmatrix}\in \mathcal J.
\]
Since $\mathcal J$ is a closed ideal of $\mathcal L(Z)$ and $\mathcal M_n \subset \mathcal J$ by definition, we get that
$[\mathcal M_n] \subset \mathcal J$ and  $[\mathcal M_n]^{n+1}\subset \mathcal J^{n+1}$.
By passing to the closures one has
\[
\overline{[\mathcal M_n]^{n+1}}\subset \overline{\mathcal J^{n+1}} \subset \mathcal M_n.
\]
Note that $\overline{[\mathcal M_n]^{n+1}}\varsubsetneq \mathcal M_n$,  since $\overline{[\mathcal M_n]^{n+1}}$ is a closed ideal of $\mathcal L(Z)$, while
$\mathcal M_n$  fails to be a closed ideal of $\mathcal L(Z)$ by construction.

\smallskip

(ii) For $n = 1$ it suffices to note that  $\mathcal M_1$ is not an ideal of $\mathcal L(Z)$, so that  $\mathcal M_1 \varsubsetneq [\mathcal M_1]$. For $n \ge 2$ 
recall that 
\[
\begin{bmatrix}
0&0\\
S^n&0
\end{bmatrix} =
\left(\begin{bmatrix}
0&0\\
I_X&0
\end{bmatrix}\circ T\right)\circ T^{n-1}
\in  [\mathcal M_n]^n,
\]
since $\begin{bmatrix}
0&0\\
I_X&0
\end{bmatrix}\circ T \in  [\mathcal M_n]$. 
It was verified in  \eqref{1409} that 
$\begin{bmatrix}
0&0\\
S^n&0
\end{bmatrix} \notin \mathcal M_n$, so that 
$[\mathcal M_n]^n \not\subset \mathcal M_n$ for $n \ge 2$. 
\end{proof}

According to  Proposition \ref{general+}.(i)  there are Banach spaces $X$ and non-trivial closed $4$-subideals 
$\mathcal M \in \mathcal{SI}_4(\mathcal L(X)) \setminus \mathcal{SI}_3(\mathcal L(X))$
for which  $\overline{[\mathcal M]^4} \varsubsetneq  \mathcal M$ and $[\mathcal M]^3 \not\subset \mathcal M$. 
A comparison with Proposition  \ref{andru}  suggests  the following 
 
\medskip

\noindent \textbf{Problem}.  Does there exist a space $X$ and $\mathcal M \in \mathcal{SI}_3(\mathcal L(X))$ for which 
\begin{equation}\label{and}
[\mathcal M]^3 \not\subset \mathcal M \ ?
\end{equation}

Finally, for completeness we display a few  examples of closed subalgebras of  $\mathcal L(X)$ that fail to be
$n$-subideals for any $n \in \mathbb N$. 
Let  $X$ be an infinite-dimensional Banach space and
\[
\mathcal M = span(x^* \otimes x)  \subset \mathcal L(X),
\]
where $x \in X$ and $x^* \in X^*$ are normalised vectors. It follows from  Proposition \ref{propA} that
the closed subalgebra $\mathcal M \notin \mathcal{SI}_{n}(\mathcal L(X))$ for any $n \in \mathbb N$.
For another large  class of simple examples,  let
 \[
 \mathcal M = span(I_X) + \mathcal B,
 \]
where  $\mathcal B \subset \mathcal L(X)$ is any closed subalgebra such that the linear quotient space $\mathcal L(X)/\mathcal B$ is at least $2$-dimensional. 
In this case one applies the fact that if $\mathcal I \in \mathcal{SI}_n(\mathcal L(X))$ for some $n \in \mathbb N$ and  $I_X \in \mathcal I$, then
$\mathcal I = \mathcal L(X)$ by Lemma \ref{newlemma}.
Moreover, if $\mathcal L(X)/\mathcal K(X)$ is at least $2$-dimensional, then  $\mathcal M = span(I_X) + \mathcal K(X)$
is a closed Lie ideal of $\mathcal L(X)$ which is not an $n$-subideal for any $n \in \mathbb N$.

\smallskip
 
There  are much subtler examples of this phenomenon, including closed subalgebras $\mathcal M$ that satisfy $\mathcal A(X) \varsubsetneq \mathcal M \varsubsetneq \mathcal K(X)$
for certain spaces $X$.

 \begin{example}\label{nonil2} 
There is a Banach space $Z$ without the A.P. and a closed subalgebra $\mathcal A(Z) \subset  \mathcal M \subset \mathcal K(Z)$,
 such that $\mathcal M \notin \mathcal{SI}_{n}(\mathcal L(Z))$ for any $n \in \mathbb N$.
 \end{example}
 
 \begin{proof} 
 Let $X$ be a Banach space without the A.P. for which there is an operator $S\in \mathcal K(X)$ such that $S^n\notin\mathcal A(X)$ for any $n\in\mathbb N$. 
Spaces $X$ having this property exist by \cite[Theorem 2.9]{TW22}, even among the closed subspaces of $\ell^p$ for $p \neq 2$.
(See also  \cite[Example 5.24 and Corollary 5.25]{ST11}  as well as \cite[Proposition 3.1]{TW21} for alternative constructions.)
 
 Put $Z=X\oplus X$ and $T=\begin{bmatrix}
S&0\\
0&0
\end{bmatrix} \in \mathcal K(Z)$. Let
\[
M_0: = span(\{T^n:  n\in\mathbb N\})+\mathcal A(Z).
\]
Hence $\mathcal M:=\overline{M_0}$ is a closed subalgebra of $\mathcal L(Z)$, for which 
$\mathcal A(Z)\subset  \mathcal M\subset\mathcal K(Z)$. Suppose to the contrary that $\mathcal M \in \mathcal{SI}_{n}(\mathcal L(Z))$ for some $n \in \mathbb N$. Then
\[
\begin{bmatrix}
0&0\\
S^{n+1}&0
\end{bmatrix} = \begin{bmatrix}
0&0\\
S&0
\end{bmatrix}\circ T^n  \in  \mathcal M
\] 
by Lemma \ref{newlemma}.
On the other hand,  if $U = \begin{bmatrix}
U_{11} &U_{12}\\
U_{21}&U_{22}
\end{bmatrix} \in  \mathcal M$,
then $U_{21} \in \mathcal A(X)$ by approximation. Hence 
$S^{n+1}\in\mathcal A(X)$, which  contradicts the choice of  $S$.
 \end{proof}

\smallskip

\textit{Acknowledgements}.
We are indebted to Niels Laustsen (Lancaster)  for a question at the conference  
\textit{Structures in Banach spaces} (Erwin Schr\"odin\-ger Institute, Vienna) in March 2025
which led to Theorem \ref{nsubidchain}. We thank the referee for a very careful reading of the manuscript and in particular for providing an argument for the 
subcase  $(m-1)p=q$ from alternative (4)  of Theorem \ref{asi3}.(iii), which is noticeably shorter than the original one.
Research of H. Wirzenius is supported by the Czech Science Foundation grant  25-15444K and by the Czech Academy of Sciences CAS (RVO 67985840, project L100192451).


\begin{thebibliography}{9}

 \bibitem{AS74}  R.K~Amayo and I.N.~Stewart, \emph{Infinite-dimensional Lie algebras} (Noordhoff International Publishing, 1974).

 \bibitem{A58} V.A.~Andrunakievich, \emph{Radicals of associative rings I} (Russian), Mat. Sb. (N.S) \textbf{44(86)} (1958), 179--212. 

 
  \bibitem{BP60} C.~Bessaga and A.~Pe{\l}czy\'{n}ski, \emph{Banach spaces non-isomorphic to their Cartesian squares. I}, Bull. Acad. Polon. Sci. S\'{e}r. Sci. Math. Astr. Phys. \textbf{8}
  (1960), 77--80.
  
  \bibitem{CS90}  B.~Carl and I.~Stephani, \emph{Entropy, compactness and the approximation of operators}, Cambridge Tracts in Math., vol. 98 (Cambridge University Press, 1990). https://doi.org/10.1017/CBO9780511897467
 
 \bibitem{D00} H.G.~Dales, \emph{Banach Algebras and Automatic Continuity}, London Math.\ Soc.\ Monogr. (N.S.), vol. 24 (Clarendon Press, Oxford, 2000). https://doi.org/10.1093/oso/9780198500131.001.0001
 
 \bibitem{DJ94} H.G.~Dales and H.~Jarchow, \emph{Continuity of homomorphisms and derivations from algebras of approximable and nuclear operators}, Math. Proc. Cambridge Philos. Soc. \textbf{116}~(1994), 465--473. https://doi.org/10.1017/S0305004100072741
  
  \bibitem{D75} A.M.~Davie, \emph{The Banach approximation problem}, J. Approximation Theory \textbf{13}~(1975), 392-394. https://doi.org/10.1016/0021-9045(75)90022-2
  
  \bibitem{DJT95} J.~Diestel, H.~Jarchow and A.~Tonge, \emph{Absolutely Summing Operators},
Cambridge Stud.\ Adv.\ Math., vol. 43 (Cambridge University Press, 1995). https://doi.org/10.1017/cbo9780511526138
  
  \bibitem{D77} P.G.~Dixon, \emph{Nonseparable Banach Algebras Whose Squares are Pathological}, J. Functional Analysis~\textbf{26} (1977), 190--200. https://doi.org/10.1016/0022-1236(77)90010-6
   
   \bibitem{F72} T. Figiel, \emph{An example of infinite dimensional reflexive Banach space non-isomorphic to its Cartesian square}, Studia Math. \textbf{42} (1972), 295-306. https://doi.org/10.4064/sm-42-3-295-306

  \bibitem{FMS82} C.K.~Fong, C.R.~Miers and A.R.~Sourour, \emph{Lie and Jordan ideals of operators on Hilbert space},  Proc. Amer. Math. Soc.~\textbf{84} (1982), 516--520. https://doi.org/10.1090/s0002-9939-1982-0643740-0
 
 \bibitem{FR83} C.K.~Fong and H.~Radjavi, \emph{On ideals and Lie ideals of compact operators}, Math.\ Ann.~\textbf{262} (1983), 23--28. https://doi.org/10.1007/bf01474167 
   
 \bibitem{FSZ21} D.~Freeman, Th.~Schlumprecht and A.~Zs\'ak, 
\emph{Banach spaces for which the space of operators has  $2^\mathfrak c$  closed ideals}, Forum Math. Sigma \textbf{9} (2021), 20 pp. https://doi.org/10.1017/fms.2021.23

 
 \bibitem{GLT12}  D.~Galicer, S.~Lassalle and P.~Turco,    \emph{The ideal of $p$-compact operators: a tensor product approach}, Studia Math.~\textbf{211} (2012), 269--286. https://doi.org/10.4064/sm211-3-8
 
  \bibitem{GW04}  B.J.~Gardner and R.~Wiegandt,  \emph{Radical Theory of Rings}, Monogr. Textbooks Pure Appl. Math., vol. 261 (Marcel Dekker Inc., 2004). https://doi.org/10.1201/9780203913352
  
 \bibitem{GKS86} Y.~Gordon, H.~K{\"o}nig and C.~Sch{\"u}tt, \emph{Geometric and probabilistic estimates for entropy and approximation numbers of operators},
J. Approx. Theory \textbf{49} (1987), 219--239. https://doi.org/10.1016/0021-9045(87)90100-6 
  
 \bibitem{JPS20} W.B.~Johnson, G.~Pisier and G.~Schechtman, \emph{Ideals in $L(L_1)$}, Math.\ Ann.~\textbf{376} (2020), 693--705. https://doi.org/10.1007/s00208-019-01934-0 
  
  \bibitem{JS21} W.B.~Johnson and G.~Schechtman, \emph{The number of closed ideals in $L(L_p)$}, Acta Math.~\textbf{227} (2021), 103--113. https://doi.org/10.4310/acta.2021.v227.n1.a2 

  \bibitem{KST12} E.~Kissin, V.S.~Shulman and Yu.V.~Turovskii, \emph{Topological radicals and Frattini theory of Banach Lie algebras}, Integral Equations Operator Theory~\textbf{74} (2012), 51--121. https://doi.org/10.1007/s00020-012-1990-8 
  
  \bibitem{K86} H.~K{\"o}nig, \emph{Eigenvalue distribution of Compact Operators}, Oper. Theory Adv. Appl., vol. 16 (Birkh{\"a}user, 1986). https://doi.org/10.1007/978-3-0348-6278-3 

 
   \bibitem{L01} N.J.~Laustsen, \emph{Matrix multiplication and composition of operators on the direct sum of an infinite sequence of Banach spaces}, Math. Proc. Cambridge Philos.  Soc.~\textbf{131} (2001), 
   165--183. https://doi.org/10.1017/s0305004101005138 

 \bibitem{L02} N.J.~Laustsen, \emph{Maximal ideals in the algebra of operators on certain Banach spaces}, Proc. Edinb. Math. Soc. (2) \textbf{45} (2002), 523--546. https://doi.org/10.1017/s0013091500001097 
 
\bibitem{LL05} N.J.~Laustsen and R.J.~Loy, \emph{Closed ideals in the Banach algebra of operators on a Banach space}, Topological algebras, their applications, and related topics, Banach Center Publ., vol. 67, pp. 245--264. https://doi.org/10.4064/bc67-0-20 
 
  \bibitem{LW26} N.J.~Laustsen and H.~Wirzenius, \emph{Compactness of compositions of strictly singular operators on direct sums of Baernstein, Schreier and $\ell_p$-spaces},
 Proc. Amer. Math. Soc. \textbf{154} (2026), 2345--2356.   https://doi.org/10.1090/proc/17594 

 \bibitem{LT77} J.~Lindenstrauss and L.~Tzafriri, \emph{Classical Banach Spaces. I, Sequence Spaces}, Ergebnisse der Mathematik und ihrer Grenzgebiete, Band 92 (Springer-Verlag, Berlin, 1977). https://doi.org/10.1007/978-3-642-66557-8 
 
  \bibitem{LW89} R.J.~Loy and G.A.~Willis, \emph{Continuity of derivations on $\mathcal B(E)$ for certain Banach spaces $E$}, J. London Math. Soc. (2) \textbf{40} (1989), 327--346. https://doi.org/10.1112/jlms/s2-40.2.327

 \bibitem{OT05} E.~Odell and H-O.~Tylli,
\emph{Weakly compact approximation in Banach spaces}, Trans. Amer. Math. Soc.~\textbf{357} (2005), 1125--1159. https://doi.org/10.1090/s0002-9947-04-03684-0 

 \bibitem{O12}  E.~Oja, \emph{A remark on the approximation of $p$-compact operators by finite-rank operators}, J. Math. Anal. Appl.~\textbf{387} (2012), 949--952. https://doi.org/10.1016/j.jmaa.2011.09.055 
 
 \bibitem{P94} T.W.~Palmer, \emph{Banach Algebras and the General Theory of ${}^*$-Algebras. Vol. 1. Algebras and Banach Algebras}, Encyclopedia Math. Appl., vol. 49 (Cambridge University Press, 1994). https://doi.org/10.1017/cbo9781107325777 

  
 \bibitem{PW13} S.~Patnaik and G.~Weiss, \emph{Subideals of operators}, J.\ Operator Theory~\textbf{70} (2013), 355--373. https://doi.org/10.7900/jot.2011sep02.1926 
 
  \bibitem{PW12}  S.~Patnaik and G.~Weiss, \emph{Subideals of operators II}, Integral Equations Operator Theory \textbf{74} (2012), 587-600. https://doi.org/10.1007/s00020-012-2007-3 

 
 \bibitem{PW14} S.~Patnaik and G.~Weiss, \emph{Subideals of operators - a survey and introduction to subideal-traces},
Operator Theory in Harmonic and Non-commutative Analysis (Cham), Oper. Theory Adv. Appl., vol. 240, pp. 221--234 (Birkh\"{a}user, 2014). https://doi.org/10.1007/978-3-319-06266-2

 \bibitem{PP69} A.~Persson and A.~Pietsch,  \emph{$p$-nukleare und $p$-integrale Abbildungen in Banachr{\"a}umen}, Studia Math.~\textbf{33} (1969), 19--62. https://doi.org/10.4064/sm-33-1-19-62 
  
\bibitem{Pi80} A.~Pietsch, \emph{Operator Ideals}, North-Holland Mathematical Library, vol. 20 (North-Holland, Amsterdam, 1980).  https://doi.org/10.1016/s0924-6509(09)x7001-7 

 
\bibitem{Pi14} A.~Pietsch, \emph{The ideal of $p$-compact operators and its maximal hull},
Proc. Amer. Math. Soc.~\textbf{142} (2014), 519--530. https://doi.org/10.1090/s0002-9939-2013-11758-2 

\bibitem{P69}  H.~Porta, \emph{Two sided ideals of operators}, Bull. Amer. Math. Soc. \textbf{75} (1969), 599--602. https://doi.org/10.1090/s0002-9904-1969-12254-8 

 \bibitem{R82}  O.I.~Reinov, \emph{Approximation properties of order $p$ and the existence of non-$p$-nuclear operators with $p$-nuclear second adjoints},
 Math. Nachr.~\textbf{109} (1982), 125--134. https://doi.org/10.1002/mana.19821090112 
 
  \bibitem{R64} W. Rudin, \emph{Principles of Mathematical Analysis}, 3. ed. (McGraw-Hill, 1976).
  
\bibitem{Sch51} E.~Schenkman, \emph{A theory of subinvariant Lie algebras}, Amer. J. Math.~\textbf{73} (1951), 453--474. https://doi.org/10.2307/2372187 

 \bibitem{SZ18} Th.~Schlumprecht and A.~Zs\'ak, \emph{The algebra of bounded linear operators on $\ell_p \oplus \ell_q$ has infinitely many closed ideals}, 
J.\ Reine Angew.\ Math.~\textbf{735} (2018), 225--247. https://doi.org/10.1515/crelle-2015-0021 
 
 \bibitem{ST05}  V.S.~Shulman and Yu.V.~Turovskii, \emph{Topological radicals, I. Basic properties, tensor products and joint quasinilpotence}. 
 Topological Algebras, their Applications and Related Topics. Banach Center Publ. 67 (2005), pp. 293--333. https://doi.org/10.4064/bc67-0-25 

\bibitem{ST11}  V.S.~Shulman and Yu.V.~Turovskii, \emph{Topological radicals, II. Applications to  spectral theory of multiplication operators.} Elementary operators and their applications.
Oper. Theory Adv. Appl., vol.  212, pp. 45--114 (Birkh{\"a}user/Springer, 2011).  https://doi.org/10.1007/978-3-0348-0037-2


\bibitem{ST14}  V.S.~Shulman and Yu.V.~Turovskii, \emph{Topological radicals, V. From algebra to spectral theory.} Oper. Theory Adv. Appl., vol. 233, pp. 171--280
(Birkh{\"a}user/Springer, 2014).  https://doi.org/10.1007/978-3-0348-0502-5

\bibitem{SK02}  D.P.~Sinha and A.K.~Karn, \emph{Compact operators whose adjoints factor through  subspaces of $\ell_p$}, Studia Math.~\textbf{150} (2002), 17--33. https://doi.org/10.4064/sm150-1-3 

 
\bibitem{Ta12a}  M.~Tarbard, \emph{Operators on Banach Spaces of Bourgain-Delbaen Type}, Ph.D.-thesis, University of Oxford, 2013. (arXiv:1309.7469)

\bibitem{Ta12}  M.~Tarbard, \emph{Hereditarily indecomposable, separable $\mathcal L_\infty$ Banach spaces with $\ell_1$ dual having few but not very few operators},
J. Lond. Math. Soc. (2) ~\textbf{85} (2012), 737--764. https://doi.org/10.1112/jlms/jdr066 

\bibitem{TW21} H-O.~Tylli and H.~Wirzenius, \emph{The quotient algebra of compact-by-approximable operators on Banach spaces failing the approximation property},
 J.\ Aust.\ Math.\ Soc.~\textbf{110} (2021), 266--288. https://doi.org/10.1017/s1446788719000211 


\bibitem{TW22} H-O.~Tylli and H.~Wirzenius, \emph{Closed ideals in the algebra of compact-by-approximable operators}, J.\ Funct.\ Anal.~\textbf{282} (2022), Paper No. 109328, 47 pp. https://doi.org/10.1016/j.jfa.2021.109328 


 \bibitem{TW23} H-O.~Tylli and H.~Wirzenius, \emph{Exotic closed subideals of algebras of bounded operators},  Proc. Amer. Math. Soc. ~\textbf{152} (2024), 987--1002. https://doi.org/10.1090/proc/16579 
 
 \bibitem{TW25} H-O.~Tylli and H.~Wirzenius, \emph{Structure of closed subideals of $\mathcal L(X)$}, submitted for publication.
 
  \bibitem{V90} J.V.~Varga, \emph{On unitary invariant ideals in the algebra of compact operators},  Proc. Amer. Math. Soc.~\textbf{108} (1990), 789--794. https://doi.org/10.2307/2047802 
  
 \bibitem{W23}  H.~Wirzenius, \emph{Quotient algebras of Banach operator ideals related to non-classical approximation properties},
J.\ Math.\ Anal.\ Appl.~\textbf{517} (2023), Paper No. 126637, 33 pp. https://doi.org/10.1016/j.jmaa.2022.126637 


\end{thebibliography}
\end{document}